\documentclass[review,10pt]{elsarticle}
\usepackage[utf8]{inputenc}
\usepackage{microtype}
\usepackage[margin=2.5cm]{geometry}
\usepackage{setspace}
\usepackage{siunitx}
\usepackage[pagewise]{lineno}
\usepackage[english]{babel}
\usepackage{color}
\usepackage{booktabs}
\usepackage{longtable}
\usepackage[numbers]{natbib}
\usepackage[most]{tcolorbox} 
\usepackage{ragged2e}
\usepackage[overload]{empheq}
\usepackage[justification=justified]{caption}
\usepackage{amssymb}

\usepackage{enumitem}

\usepackage{amsmath,amsfonts,amssymb,mathtools}
\usepackage{cases}
\usepackage{makecell}
\usepackage{multirow}
\usepackage{graphicx,float}
\usepackage{algpseudocode}
\usepackage{pdflscape}
\usepackage{tabularx}
\usepackage{xcolor}
\usepackage{colortbl}

\usepackage[]{hyperref}
\hypersetup{colorlinks, linkcolor=blue, citecolor=blue, urlcolor=blue}

\usepackage[ruled,vlined,linesnumbered]{algorithm2e}
\DeclareRobustCommand{\officialeuro}{%
  \ifmmode\expandafter\text\fi
  {\fontencoding{U}\fontfamily{eurosym}\selectfont e}}
\usepackage{framed} 
\immediate\write18{%
makeindex Main_File.nlo -s nomencl.ist -o Main_File.nls 
}
\usepackage{multicol} 
\usepackage{nomencl}[noprefix] 
\makenomenclature
\renewcommand*\nompreamble{\begin{multicols}{2}}
\renewcommand*\nompostamble{\end{multicols}}

\def\tsc#1{\csdef{#1}{\textsc{\lowercase{#1}}\xspace}}
\tsc{WGM}
\tsc{QE}
\tsc{EP}
\tsc{PMS}
\tsc{BEC}
\tsc{DE}

\begin{document}

    \justifying

    \begin{frontmatter} 
        \title{A Decomposition Algorithm for Bilevel Price–Flexibility Coordination Between a Distribution System Operator and Energy Communities with a Mixed-Integer Follower}



        \author[1]{Fernando García-Muñoz\corref{mycorrespondingauthor}}\ead{fernando.garciam@usach.cl}
        \cortext[mycorrespondingauthor]{Corresponding author}
        \author[2]{José Pablo Chaves-Ávila}
        \author[2]{Matteo Troncia}

        \address[1]{University of Santiago of Chile (USACH), Faculty of Engineering, Industrial Engineering Department, Chile}

        \address[2]{Instituto de Investigación Tecnológica, Universidad Pontificia Comillas, Madrid, Spain}

\begin{abstract}
Coordinating flexibility from energy communities (ECs) in low-voltage distribution networks (LV-DNs) to address congestion and voltage issues in medium-voltage DNs (MV-DNs) requires aligning EC objectives with network needs. This paper proposes a bilevel coordination model in which the MV-DN operator sets flexibility remuneration prices to incentivize ECs to adjust their operation. The upper level minimizes MV-DN operating costs, including flexibility procurement to manage congestion and reduce PV curtailment, while each EC minimizes its net operating cost by scheduling demand, PV generation, and battery storage, accounting for grid exchanges, remuneration, user flexibility costs, and LV-DN constraints. To handle discrete lower-level decisions, we develop a logic-based Benders decomposition (LBBD) method using affine optimality cuts derived from lower-level value functions and optimal flexibility responses, without relying on duality. For larger systems, two scalable LBBD formulations (I-II) introduce DN approximations to reduce computational complexity while preserving the bilevel coordination structure. We evaluate the methods on IEEE 13- and 33-bus MV-DNs connected to the CIGRE 18-bus system and reduced IEEE European LV-DNs, respectively. Across 30 scenarios varying EC configurations and congestion conditions, the LBBD method converges in a finite number of iterations while preserving discrete decisions. Both scalable formulations substantially reduce computation time while maintaining small objective deviations relative to the original formulation, with LBBD-II achieving the greatest computational savings. The comparison with bid-based, ADMM, and nodal pricing approaches shows that similar objective values can conceal differences in flexibility pricing and provision patterns, whereas the bilevel framework endogenously captures the interdependence between remuneration decisions and optimal EC responses.
\end{abstract}


        
\begin{keyword}
Mixed-integer bilevel optimization \sep
Logic-based Benders decomposition \sep
Hierarchical coordination \sep
Flexibility Requirements \sep
Distribution networks
\end{keyword}

\end{frontmatter}

\normalsize
\section{Introduction}\label{Intro_Chap}
The increasing deployment of distributed energy resources (DERs) has made aggregation a key mechanism for enabling flexibility to participate in electricity markets and system operation \cite{STEKLI2022100940}. This role is increasingly recognized by the European regulatory framework, which promotes the activation of distributed resources in response to evolving system needs and network constraints \cite{JIMENOHUARTE2026115469}. Recent developments, including independent aggregation \cite{SCHITTEKATTE2021106971}, flexible connection arrangements \cite{DESANTI2025126260}, and local flexibility procurement \cite{ESSAYEH2025102061}, further expand opportunities for these resources to provide and monetize flexibility. However, broader market access does not necessarily guarantee that such flexibility can be delivered where and when it is required, since local network constraints may limit its effective contribution to system operation \cite{OIKONOMOU2020106219}. This creates a coordination challenge for distribution system operators (DSOs), who require complementary approaches to align available flexibility with local network needs \cite{VALAREZO2026102410,FOROULI2025101875}. 

Addressing this challenge relies on the flexibility available from DERs operated by consumers and prosumers \cite{mousa2024recent}, which can modify their net consumption or injection in response to network requirements at specific locations, times, and directions \cite{DEGEFA2021107022, ACER2025UnlockingFlexibility}. Since this flexibility is distributed across many small-scale resources, its effective provision generally requires collective coordination. In this context, aggregators and flexibility providers assemble resources from multiple users into portfolios and coordinate their participation in electricity markets and the provision of services to system operators \cite{KAISS2025115242}. Energy communities (ECs), in turn, coordinate resources at a more local level by jointly managing generation, demand, storage, and energy exchanges among their members, while retaining the possibility of participating in external markets and flexibility mechanisms directly or through an aggregator \cite{LOPEZ2024114403}. These organizational models enable individually operated DERs to provide coordinated flexibility at a scale relevant to market and network operation.

Once these DERs are organized into an aggregated flexibility response, the central challenge shifts from participation to coordination with the distribution system. At the medium-voltage (MV) level, the DSO may identify location- and time-based flexibility needs arising from anticipated congestion or other network constraints, while downstream aggregators, flexibility providers, or ECs determine whether and to what extent their resources can adjust their preferred operating schedules. However, these objectives are not necessarily aligned \cite{EVANGELOPOULOS2022107639,KARIMI2024133695}: the DSO seeks a response that improves network operation, while flexibility providers retain their own operational and economic objectives and may only deviate from their preferred schedules if adequately compensated. Thus, flexibility pricing emerges as a key coordination mechanism for aligning network requirements with the economic incentives of flexibility providers \cite{AVRAMIDIS2023108893}. 

Accordingly, researchers have proposed different approaches to coordinate flexibility through economic signals, among which bilevel optimization is particularly suitable for capturing the interdependent decisions of actors pursuing distinct objectives. However, its application in this context presents several challenges. For instance, flexibility providers often face discrete decisions related to resource activation, storage operation, or market participation, which complicates duality-based bilevel reformulations. Moreover, the computational burden can grow rapidly with the number of resources, limiting scalability to large DER portfolios. To address these challenges, this article (i) develops a logic-based Benders decomposition (LBBD) approach that preserves lower-level discrete decisions within a bilevel coordination framework between an MV-DN and multiple ECs and (ii) proposes a scalable alternative to mitigate the computational burden associated with increasing numbers of participating resources.

The remainder of this article is organized as follows. Section \ref{sec:literature} reviews the related literature on flexibility pricing and coordination mechanisms. Section \ref{Coordination_famework} presents the proposed coordination framework, including the problem setting, modeling assumptions, and four-stage scheme. Section \ref{Optimization_models} develops the optimization models for the ECs, the MV network, the bilevel coordination problem, and the internal allocation stage. Section \ref{Solution_methodology} describes the proposed solution methodology, including the LBBD approach and the scalable alternative. Section \ref{Case_Study} presents the case study and computational results, and Section \ref{Chap_Conclusions} concludes the article.

\section{Literature Review}\label{sec:literature}
The literature and the evolving regulatory framework recognize flexibility as an important resource for deferring network reinforcement investments \cite{10912486, MESSIAS2025101892}, enhancing hosting capacity \cite{FREEMAN2026100495, HAFEZIMAGHAM2025101894}, and improving the efficient operation of future electricity networks \cite{en18184833, ACERCEER2025}. However, effective flexibility coordination involves several interrelated aspects identified in the literature \cite{VILLAR2018329,MICHAELIS2025136051}. These include identifying the \textit{flexibility needs} arising from network operating conditions, characterized by their location, timing, direction, and response requirements \cite{OrmenoMejia2024, PozoCamaraLandeka2026}. Another key aspect concerns the \textit{participating actors}, their roles and responsibilities \cite{RealDecreto882026}, and the technical capabilities of the flexible resources they manage to respond to network requirements \cite{ACER2025NetworkTariffs}. In turn, \textit{remuneration mechanisms} play a central role in flexibility coordination by establishing economic incentives for participating actors to adjust their operation in response to network needs \cite{ACER2025NetworkTariffs,MITECO2026Agregador}. Together, these elements define a coordination problem in which system operators seek to address network requirements, while flexibility providers determine their operational response according to their technical capabilities and economic objectives \cite{HASHMI2023101069}. Since these objectives may not be aligned, coordination mechanisms are needed to reconcile network requirements with the decisions of flexibility providers \cite{en18195213}.

To address this coordination problem, the literature has proposed different approaches based on economic signals that incentivize flexibility providers to modify their operation and deliver the required network services \cite{MORENO2025115479}. These approaches differ primarily in how prices are determined and how they interact with the flexibility response of participating resources. Accordingly, we classify them into five groups: i) exogenous prices or tariff reductions; ii) dual-based dynamic pricing (DBDP); iii) distribution locational marginal pricing (DLMP); iv) bid-based mechanisms; and v) endogenous prices within hierarchical coordination models.

The first group relies on exogenous economic signals, in which prices, tariffs, or remuneration parameters are set before solving the coordination problem. The resulting coordination therefore focuses on how to schedule or allocate available flexibility in response to a given system request. In this regard, \cite{BACKE2020117619} uses predefined capacity-based grid tariffs to incentivize demand response, comparing individual operation with the coordinated scheduling of flexible assets by an aggregator and showing how tariff design affects aggregate peak reduction. Similarly, in \cite{LEZAMA2020102048}, a DSO specifies a flexibility request and an aggregator reschedules residential appliances to track the requested profile while accounting for predefined user remuneration and participation preferences. Along the same lines, \cite{8978550} coordinates portfolios of distributed batteries in response to external flexibility requests from DSOs, developing both centralized and distributed formulations to determine the least-cost allocation of the requested flexibility among prosumers. Extending this setting to ECs and multiple markets, \cite{COSTA2026121173} coordinates BESS and demand-side flexibility through an aggregator using defined reserve and activation prices, including geographically differentiated local-flexibility products and a profit-redistribution mechanism among community participants. Likewise, \cite{garcíamuñoz2026} uses predefined exchange prices in a bilevel coordination framework between multiple LV ECs and an upstream MV network and shifts the focus to the interaction between exchanged quantities and the resulting MV dispatch. These approaches provide a first step toward coordinating requested flexibility through scheduling or allocation decisions. However, because the economic signal is fixed ex ante, its value does not necessarily reflect the actual magnitude of the underlying system need.

In the above context, other research derives the economic signal endogenously from the network optimization problem. In particular, the DLMP approach uses the marginal value of power at each network location, typically through the dual variable associated with the nodal power-balance constraint \cite{7862921}. For example, authors in \cite{9852334} used this mechanism to value and dispatch active and reactive flexibility from DERs according to their impact on network operation. Similarly, authors in \cite{10202670} applied DLMP to DSO--energy-community coordination, where communities provide flexibility in response to an upstream request, and their remuneration reflects network congestion and location. Along the same line, \cite{HE2021106635} used DLMP as a price signal to coordinate responses from prosumers, storage systems, and EVs in a distribution market. Likewise, \cite{9444228} embedded DLMP within a bilevel DSO--aggregator interaction, allowing aggregated HVAC and EV demand to respond strategically to network-dependent prices. In a related approach, \cite{10313017} considered upward and downward flexibility requirements defined by the DSO and used DLMP to induce responses from aggregators and prosumers. Extending this framework, \cite{11282465} used DLMP to coordinate local and wholesale flexibility markets with multiple aggregators while considering uncertainty in nodal flexibility requirements. More recently, \cite{panagi2026d} derived the DSO's willingness to pay for flexibility from network operating conditions, dynamically valuing losses, voltage violations, and asset degradation within the market-clearing process. These studies show that DLMPs can provide network-sensitive signals to guide flexibility provision and coordinate DER responses. However, the resulting marginal price may not fully capture activation costs or end-users' willingness to modify demand, which ultimately determine the flexibility an aggregator can mobilize \cite{MORENO2025115479}.

To address these limitations, another stream of research adopts consensus-based coordination among the participating actors, typically through ADMM, where independent local optimization problems are coupled through agreement on exchanged power or flexibility quantities, thereby implicitly incorporating their individual objectives \cite{LIN2021117448}. The dual variables associated with these coupling conditions are iteratively updated based on the mismatch between the actors’ decisions and can then be interpreted as endogenous price signals \cite{AGUADO2023120893}. For example, \cite{grammatikos2025} applied this pricing mechanism to DSO--prosumer coordination, translating network constraints into dynamic price signals that steer flexible prosumer operation. At a higher aggregation level, \cite{en19184245} and \cite{mansouri7195884privacy} considered EV aggregators, with the former deriving nodal charging prices that reflect the marginal network impact of EV demand, and the latter embedding flexibility trading among an EV-hub aggregator, a DSO, and an upstream market operator within a generalized Nash equilibrium. The authors in \cite{HAGHPARAST2026105117} extend this logic to a hierarchical smart-building--microgrid--system-operator structure, where flexibility from multiple demand-side resources is first aggregated locally before participating in the flexibility market. A similar hierarchical coordination is considered in \cite{FATEMI2025119107} at the transmission level, where the TSO coordinates multiple flexibility providers, including storage portfolios, EV parking facilities, and flexible loads, through iteratively adjusted flexibility prices. 

The above studies show that ADMM-based coordination can derive endogenous economic signals with limited information exchange and without requiring an explicit convex reformulation of the local problems, since the dual variables are updated iteratively from mismatches between coupled decisions, making it particularly attractive for this class of problems. However, because flexibility provision commonly involves discrete or non-convex decisions related to resource activation, storage operation, or market participation, standard ADMM convergence and duality properties no longer necessarily hold \cite{Hong2016337}. Moreover, even when the dual variable can be interpreted as an economic signal, it reflects the marginal value of the associated coupling condition and therefore does not necessarily represent the economically appropriate flexibility price for the coordination objective pursued \cite{RIBEIRO202768}.

In contrast to dual-based pricing, bid-based mechanisms shift the representation of flexibility costs toward the providers, who communicate their willingness to provide flexibility through price--quantity bids/offer curves. These offers may be constructed from the operational response of flexible resources, derived from provider cost functions, or determined by participating actors \cite{10608874}, and are then cleared according to the system's flexibility needs \cite{ESSAYEH2025102061}. In this regard, \cite{9899417} constructs staircase offer curves by evaluating residential flexibility at different incentive levels and aggregating the resulting net-demand adjustments, then selects them through an AC-OPF to alleviate network constraints at minimum procurement cost. Similarly, \cite{EVANGELOPOULOS2022107639} represents competing aggregators through price--quantity bids derived from their flexibility costs and compares pay-as-bid and uniform-pricing mechanisms in a local flexibility market. Extending this logic across transmission and distribution levels, \cite{KHODABAKHSH2023101000} considers prosumers submitting standardized flexibility bids to their respective DSOs. Each DSO then adjusts the bid prices to account for the associated reduction in DN losses and rebalancing costs before submitting the resulting offers to the TSO-level flexibility market. Combining bid-based procurement with an additional network price signal, \cite{10643369} considers flexibility offer curves submitted by aggregators while the DSO jointly determines flexibility procurement and network tariffs. More recently, \cite{10922206} models both bid prices and traded quantities as market-participant decisions within a double-auction mechanism, with the DSO clearing the resulting transactions while accounting for network reconfiguration under extreme events. 

These studies provide a market-oriented representation of flexibility provision by incorporating economic and quantity information directly into the clearing process. However, coordination generally relies on previously constructed or submitted offer curves, rather than on an iterative adjustment between the economic signal and the resulting flexibility response \cite{7416249}. Consequently, the cleared outcome depends on how accurately these bids represent the providers' actual flexibility costs, constraints, and willingness to respond \cite{9312120}.

The final group determines the economic signal endogenously within the coordination problem, commonly through bilevel optimization \cite{HUANG2026112253}. Compared with the previous mechanisms, this framework embeds the differentiated roles of the participating actors into a hierarchical relationship with separate but interdependent decision levels. Each actor preserves its own objective and operational constraints, while decisions at one level affect the other's feasible and optimal response. This structure is suitable for flexibility coordination because it allows one actor to determine the economic signal according to its system-level objective and the other to optimize its operation in response \cite{GRZANIC2023121735}, so that the resulting flexibility provision emerges from the interaction between both decision levels rather than from a predefined price, a dual signal, or a previously constructed market offer.

In this setting, \cite{Beraldi2023} considers an aggregator that optimizes dynamic electricity tariffs together with its energy procurement strategy, anticipating how prosumers respond by scheduling flexible demand, PV, and BESS operation to minimize their electricity costs. By incorporating DN operating conditions into the same leader--follower interaction, \cite{9427958} allows the aggregator to set differentiated energy prices while anticipating flexible consumers' demand response, with the leader's pricing decision constrained by voltage and thermal limits. Similarly, \cite{ELMAKROUM2026121481} extends aggregator--consumer coordination by determining time-dependent flexibility rewards while households optimize the scheduling of flexible consumption in response, incorporating both flexibility estimation and different participation behavior.

Extending the aggregator--consumer setting to multiple followers, \cite{HENGGELERANTUNES2026140999} allows an aggregator to set flexibility rewards while several consumers independently optimize their flexible resources in response, with the aggregator maximizing profit from supplying the requested flexibility. At the DN level, \cite{9910430} models neighboring active distribution networks (ADNs) that set incentive prices, operational schedules, and energy exchanges, while aggregators respond by optimizing load curtailment and shifting under wholesale-price uncertainty. Similarly, \cite{10075469} considers an integrated energy system operator that determines heat prices and system dispatch, while multiple aggregators adjust building thermal demand in response. Focusing on congestion management, \cite{baghbadorani2026} lets the DSO set dynamic congestion-price adders while decentralized energy hubs respond by scheduling flexible demand, storage, generation, curtailment, and grid exchanges. At the market level, \cite{ABDOLLAHI2026100778} considers a virtual power plant (VPP) that determines flexibility procurement and regional market-clearing prices while multiple aggregators optimize the flexibility supplied by their DER portfolios, linking regional and wholesale flexibility markets under uncertainty. Finally, \cite{11563555} departs from the leader--follower structure and jointly determines P2P trading prices and exchanged quantities through Nash bargaining, so that the endogenous price and the resulting operational response are co-optimized. Overall, these approaches show the ability of endogenous pricing models to capture the interaction between economic signals and flexibility responses, although this coupling also introduces significant modeling and computational challenges.

The latter group provides the richest framework for representing flexibility coordination, since prices and operational responses are jointly determined while preserving the objectives and constraints of the participating actors. However, its solution commonly relies on KKT conditions or strong duality to replace the lower-level problem, which requires suitable convexity assumptions and becomes difficult when discrete or non-convex flexibility decisions are included. This complexity partly motivates the use of alternative pricing approaches. Dual-based mechanisms, including ADMM-based and nodal pricing schemes, provide endogenous signals with simpler coordination structures, but the resulting prices may not fully support the flexibility response when non-convex decisions or individual activation costs are present. Bid-based approaches avoid explicitly modeling this response by using submitted price--quantity offers, but their outcome depends on how accurately these offers represent the actual flexibility costs and constraints. Exogenous prices further simplify the coordination problem, although they cannot adapt the economic signal to the resulting system conditions. Consequently, there remains a trade-off between explicitly representing the price--flexibility interaction and maintaining a tractable coordination model. This work therefore retains the bilevel representation of the price--flexibility interaction, as its hierarchical structure naturally captures the distinct but interdependent decisions involved in the overall coordination problem, while preserving the discrete operational decisions commonly found in user and aggregator problems, through the following contributions:

\begin{itemize}
    \item A bilevel flexibility coordination framework between an MV-DN and multiple downstream ECs, in which the MV operator sets flexibility remuneration and the EC layer responds endogenously based on its available flexibility, DER operation, and internal costs. The coordination is embedded in a four-stage process that first establishes the EC baseline operation and identifies location-, time-, and direction-specific flexibility activations from the MV network assessment, and subsequently allocates the coordinated energy and flexibility outcomes among community members.

    \item A decomposition-based solution strategy that combines logic-based Benders decomposition with existing value-function approaches for nonlinear bilevel programming and adapts them to solve the bilevel price--flexibility coordination problem. The strategy exploits the independence of the lower-level feasible region from the flexibility prices to formulate problem-specific affine cuts that enforce follower optimality without relaxing the discrete operational decisions of the ECs.

    \item Two scalable reformulations of the solution approach are developed to reduce its computational burden. The first (LBBD-I) adopts a lossless linearized representation of the EC networks, while the second (LBBD-II) additionally incorporates a piecewise McCormick relaxation of the bilinear price--flexibility terms. These reformulations provide different trade-offs between solution accuracy and computational complexity, extending the applicability of the coordination framework to larger flexibility portfolios.
\end{itemize}

Finally, Table~\ref{tab:flex_litreview} summarizes the most relevant studies discussed in the literature review, organized by pricing mechanisms and coordination approaches. The \textit{Actors} column identifies the main participants involved in each coordination scheme, while \textit{Flex. $\uparrow/\downarrow$} indicates whether upward and downward flexibility are explicitly represented. The \textit{Net.} column specifies the power-system level considered, while \textit{N.C.} indicates whether the formulation includes network constraints. Finally, the \textit{Solution} column reports the main strategy adopted to solve the resulting coordination problem.

\begin{table*}[h!]
\centering
\caption{Comparative summary of the related literature on flexibility pricing and coordination mechanisms.}
\label{tab:flex_litreview}

\scriptsize
\setlength{\tabcolsep}{2.4pt}
\renewcommand{\arraystretch}{1.15}

\begin{tabularx}{\textwidth}{c c c c >{\raggedright\arraybackslash}X c c >{\raggedright\arraybackslash}X >{\raggedright\arraybackslash}X}
\toprule
\textbf{Ref.} & \textbf{Year} & \textbf{Price Mech.} & \textbf{Coord.} & \textbf{Actors} & \textbf{Flex. $\uparrow/\downarrow$} & \textbf{Net.} & \textbf{N.C.} & \textbf{Solution} \\
\midrule

\cite{8978550} & 2020 & Exog. & Dist. & DSO--Agg.--Users & $\checkmark$ & -- & -- & ADMM \\
\cite{LEZAMA2020102048} & 2020 & Exog. & Cent. & DSO--Agg.--Users & $\checkmark$ & -- & -- & Heuristic \\
\cite{BACKE2020117619} & 2020 & Exog. & Cent. & Agg.--Users & $\checkmark$ & -- & -- & Solver \\
\cite{COSTA2026121173} & 2026 & Exog. & Cent. & DSO--Agg.--EC & $\times$ & -- & -- & Solver \\
\cite{garcíamuñoz2026} & 2026 & Exog. & Bilevel & ECs--MV & $\times$ & MV--LV & \shortstack[l]{SOCP-LinDF} & KKT/ADMM \\
\midrule
\cite{9852334} & 2022 & DLMP & Cent. & DSO--FRs & $\checkmark$ & DN & LinDF & LP \\
\cite{10202670} & 2023 & DLMP & Dist. & DSO--ECs & $\checkmark$ & MV & ACOPF & ADMM \\
\cite{HE2021106635} & 2021 & DLMP & Hier. & MO--Users & $\times$ & DN & SOCP & ADMM \\
\cite{9444228} & 2021 & DLMP & Bilevel & DSO--Agg.--Users & $\checkmark$ & DN & LinPF & KKT/Big-M \\
\cite{10313017} & 2024 & DLMP & Bilevel & DSO--Agg.--Users & $\checkmark$ & DN & \shortstack[l]{LinDCPF} & Dist. \\
\cite{11282465} & 2026 & DLMP & Bilevel & MO--Aggs.--TSO & $\checkmark$ & TN--DN & \shortstack[l]{LinDF} & Dist./CCG \\
\cite{panagi2026d} & 2026 & DLMP & Cent. & DSO--MO--FxPs & $\checkmark$ & MV--LV & LinACPF & Solver \\
\midrule
\cite{grammatikos2025} & 2025 & DBDP & Dist. & DSO--Users & $\times$ & LV & LinPF & ADMM \\
\cite{en19184245} & 2026 & DBDP & Dist. & DSO--Agg.--EV & $\checkmark$ & DN & LinPF & ADMM \\
\cite{mansouri7195884privacy} & 2026 & DBDP & GNE & DSO--Agg.--MO & $\checkmark$ & DN & LinDF & ADMM \\
\cite{HAGHPARAST2026105117} & 2026 & DBDP & Hier. & DSO--MG--Users & $\checkmark$ & DN & LinACPF & ADMM \\
\cite{FATEMI2025119107} & 2025 & DBDP & Hier. & TSO--FxPs & $\checkmark$ & TN & LinACOPF & ADMM \\
\midrule
\cite{9899417} & 2022 & Bid-based & Cent. & DSO--Aggs.--Users & $\checkmark$ & DN & ACOPF & Iterative NLP \\
\cite{EVANGELOPOULOS2022107639} & 2022 & Bid-based & Bilevel & MO--Aggs. & $\checkmark$ & DN & ACPF & NLP solver \\
\cite{KHODABAKHSH2023101000} & 2023 & Bid-based & Bilevel & TSO--DSO--Users & $\times$ & TN--DN & \shortstack[l]{--} & WCA \\
\cite{10643369} & 2024 & Bid-based & Bilevel & DSO--Aggs. & $\times$ & MV & LinDF & KKT/Big-M \\
\cite{10922206} & 2025 & Bid-based & Bilevel & DSO--FxPs--Users & $\times$ & DN & LinDF & KKT/BL/CCG \\
\midrule
\cite{11563555} & 2026 & Endog. & Dist. & MG--MG & $\times$ & DN & LinDCPF-SOCP & Nash/BL/ADMM \\
\cite{9427958} & 2021 & Endog. & Bilevel & Agg.--Users & $\times$ & DN & SOCP & KKT/SOCP \\
\cite{9910430} & 2023 & Endog. & Bilevel & DSO--Agg. & $\times$ & DN--DN & LinACPF & KKT/ADMM \\
\cite{10075469} & 2023 & Endog. & Bilevel & MO--Agg. & $\times$ & DN--DHN & LinDF-linDHN & KKT/CCG \\
\cite{Beraldi2023} & 2023 & Endog. & Bilevel & Agg.--Users & $\times$ & -- & -- & Heuristic \\
\cite{ELMAKROUM2026121481} & 2026 & Endog. & Bilevel & Agg.--Users & $\times$ & -- & -- & KKT/MILP \\
\cite{HENGGELERANTUNES2026140999} & 2026 & Endog. & Bilevel & Agg.--Users & $\times$ & -- & -- & PSO \\
\cite{baghbadorani2026} & 2026 & Endog. & Bilevel & DSO--Agg. & $\checkmark$ & DN & PTDF & FY/SCA \\
\cite{ABDOLLAHI2026100778} & 2026 & Endog. & Bilevel & VPP--Agg. & $\checkmark$ & DN & LinACPF & KKT/MILP \\

\midrule
\textbf{This article} & \textbf{2026} & \textbf{Endog.} & \textbf{Bilevel} & \textbf{MV--ECs} & $\boldsymbol{\checkmark}$ & \textbf{MV--LV} & \textbf{\shortstack[l]{SOCP-LinDF}} & \textbf{LBBD} \\

\bottomrule
\end{tabularx}

\vspace{1mm}

\scriptsize
\textbf{Abbreviations.}
Agg. = Aggregator;
BL = Bilinear Linearization;
CCG = Column-and-Constraint Generation;
Cent. = Centralized;
DBDP = Dual-Based Dynamic Pricing;
DF = DistFlow;
DHN = District Heating Network;
DLMP = Distribution Locational Marginal Price;
Dist. = Distributed;
EC = Energy Community;
Endog. = Endogenous;
Exog. = Exogenous;
FR = Flexible Resource;
FxP = Flexibility Provider;
FY = Fenchel--Young;
GNE = Generalized Nash Equilibrium;
Hier. = Hierarchical;
LBBD = Logic-Based Benders Decomposition;
LinDF = Linearized DistFlow;
LinPF = Linearized Power Flow;
linDHN = Linearized District Heating Network;
LMP = Locational Marginal Price;
LP = Linear Programming;
MG = Microgrid;
MO = Market Operator;
PTDF = Power Transfer Distribution Factor;
SCA = Successive Convex Approximation;
SOCP = Second-Order Cone Programming;
WCA = Water Cycle Algorithm.
\end{table*}

\section{Coordination Framework} \label{Coordination_famework}
\begin{figure}[h]
    \centering
    \includegraphics[width=1.0\textwidth]{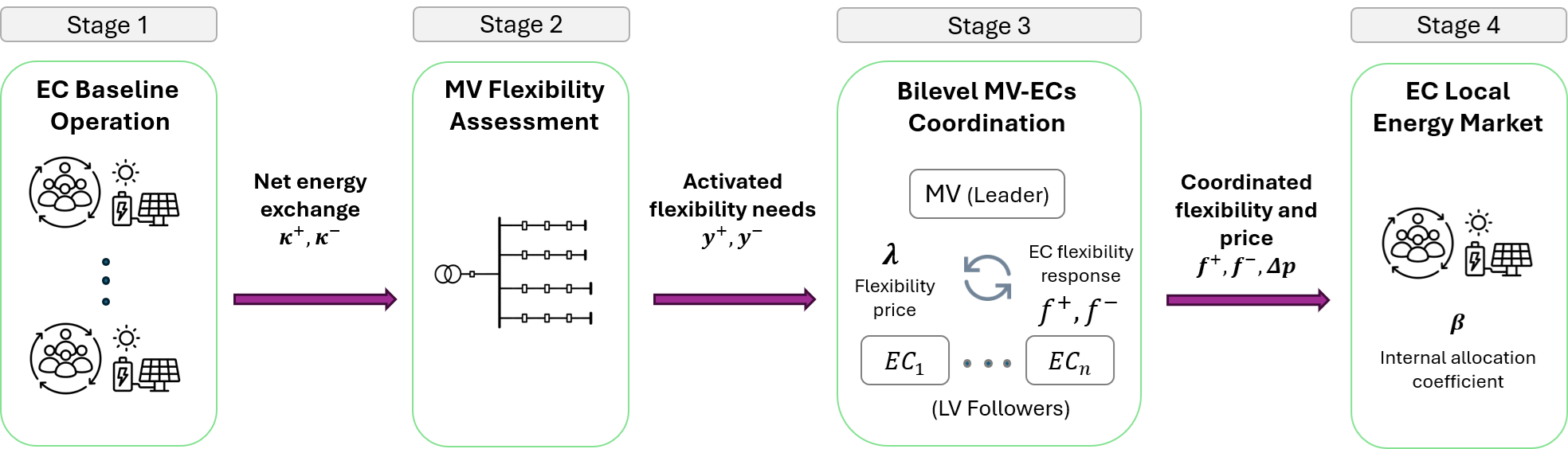}
    \caption{Schematic representation of the four-stage bilevel coordination model}
    \label{fig:Bilevel_Scheme}
\end{figure}

To coordinate flexibility between an MV-DN operated by the DSO and multiple ECs located in downstream LV-DNs, this paper proposes a four-stage framework illustrated in Fig.~\ref{fig:Bilevel_Scheme}. The framework separates assessing network operating conditions and identifying flexibility needs from the subsequent economic coordination among participating actors. This distinction allows flexibility requirements to be established before determining how the ECs respond to the economic incentives offered by the MV-DN operator. Thus, in Stage 1, each EC determines its preferred baseline operation independently of the MV-DN by scheduling its local demand and DERs and defining the resulting power exchange with the upstream grid. Stage 2 incorporates these baseline exchanges into the MV-DN assessment, where the DSO evaluates voltage conditions, line congestion, and renewable curtailment to identify the flexibility required at each EC connection point. This assessment determines the location, timing, and direction of the required response, distinguishing between upward and downward flexibility, while leaving its magnitude to be determined in the subsequent coordination stage.

In Stage 3, the flexibility activation decisions obtained in Stage 2 are fixed, and the coordination problem is formulated as a bilevel optimization model. The MV-DN operator determines flexibility remuneration prices according to its network operating objectives, anticipating how the ECs respond by adjusting their demand and DER schedules to minimize their operating costs, subject to their local network and resource constraints. The resulting flexibility quantities are therefore determined through the interaction between the remuneration prices and the optimal responses of the ECs. Then, in Stage 4, the coordinated EC-level energy and flexibility schedules are transferred to the internal community market, where the resulting energy positions and flexibility actions are allocated among community members according to predefined participation coefficients. Although the bilevel formulation considers distinct objectives and decision-making roles, the problem is solved centrally, assuming access to control DER scheduling and flexibility provision across the participating networks. Likewise, the framework assumes that the necessary metering, communication, and energy-management infrastructure is available to support the operational control and information exchange required throughout the coordination process.

Flexibility in this framework is understood as the ability to modify demand relative to its baseline operation by either reducing or increasing consumption over the scheduling horizon. Both conventional MV demand nodes and the ECs connected to the MV are assumed to include a controllable demand component that can be reduced by a predefined fraction of the corresponding baseline demand and shifted to other periods, so that total upward and downward adjustments remain balanced over the horizon. At the EC level, this demand-side flexibility is coordinated together with the available DERs, including PV generation and BESS, which provide additional operational degrees of freedom for modifying the EC power exchange with the MV network. EC members' willingness to provide demand-side flexibility is represented by an individual flexibility cost that captures the opportunity cost of modifying their preferred demand profile. This cost is differentiated across users and time according to their demand and available DER capacity, with greater PV and BESS availability relative to peak demand reducing the corresponding flexibility cost. Consequently, demand shifting is driven by the economic incentive provided by the flexibility remuneration, so that the EC response reflects both the value of the signal received from the MV level and the heterogeneous willingness of its members to modify their operation.

Finally, in Stage 4, the community energy is allocated among EC members using predefined participation coefficients. Each coefficient combines the member's relative share of PV and BESS capacity with its relative peak demand, so that the allocation measures both its contribution to community resources and its energy needs. The coefficients are normalized to allocate the entire community energy pool and are consistent with collective self-consumption schemes in which participants agree on predefined sharing coefficients. After this allocation, members with surplus energy can exchange it internally with members facing a deficit, while only the remaining net position is exchanged with the external grid.

\section{Optimization Models} \label{Optimization_models}
This section presents the optimization models of the proposed coordination framework. First, we formulate the baseline EC operation and MV flexibility assessment models. These models are then extended to establish the bilevel coordination structure, introducing the necessary modifications to represent the interaction between flexibility remuneration and the ECs' operational responses. Finally, we present the internal EC allocation model to distribute the coordinated energy and flexibility outcomes among community members.

\subsection{EC Baseline Operation}\label{EC_baseline_model}
Consider a set of ECs indexed by $e \in \mathcal{E}$. Each EC $e$ is electrically represented by a radial LV-DN $\mathcal{G}_e=(\mathcal{B}_e,\mathcal{L}_e)$, where $\mathcal{B}_e$ denotes the set of buses and $\mathcal{L}_e$ the set of distribution lines. The EC is operated over a finite scheduling horizon $t\in\mathcal{T}$ with time resolution $\Delta t$. The set $\mathcal{B}_e^{A}\subseteq\mathcal{B}_e$ identifies user buses, which may host electrical demand, PV generation, and BESS units, while the remaining buses represent internal network nodes without controllable resources, and a reference bus $\mathcal{B}_e^{ref}\subseteq\mathcal{B}_e$ defines the electrical interface between the EC and the upstream grid. The EC model determines the DN's feasible operation by scheduling user demand, PV generation, BESS charging and discharging, and the resulting power exchange with the upstream grid. In this base model, PV generation and storage operate as collective EC resources from an electrical perspective, without reflecting their economic allocation among individual community members. A subsequent community-allocation model addresses this internal allocation, along with the corresponding local-market exchanges. In this regard, the EC's electrical operation is represented through a second-order cone relaxation (SOCR) that includes active and reactive power flows, nodal voltage magnitudes, network losses, and line-capacity limits. Accordingly, for each EC $e\in\mathcal{E}$ the optimization problem minimizes its operating cost over the scheduling horizon $\mathcal{T}$ as follows:
\begin{equation}
\min F_e =\sum_{t\in\mathcal{T}}\sum_{i\in\mathcal{B}_{e}^{ref}}\left(\lambda^{BG}_{t}\kappa^{bg}_{i,t}-\lambda^{SG}_{t}\kappa^{sg}_{i,t}\right)S_b+\sum_{t\in\mathcal{T}}\sum_{i\in\mathcal{B}^{A}_{e}}\left(C^{PV}pv_{i,t}+C^{DS}ds_{i,t}\right)S_b+\epsilon^{loss}\sum_{t\in\mathcal{T}}\sum_{(i,j)\in\mathcal{L}_{e}}R_{i,j}l_{i,j,t}.
\label{eq:EC_obj}
\end{equation}
The first term in \eqref{eq:EC_obj} represents the net cost of exchanging energy with the upstream grid at buses $i\in\mathcal{B}_{e}^{ref}$, where $\kappa^{bg}_{i,t}$ and $\kappa^{sg}_{i,t}$ denote the power purchased from and sold to the grid at time $t$, respectively, and $\lambda^{BG}_{t}$ and $\lambda^{SG}_{t}$ are the corresponding buying and selling prices. The second term accounts for the operation of DERs located at user buses $i\in\mathcal{B}^{A}_{e}$, where $pv_{i,t}$ is the PV generation, $ds_{i,t}$ is the BESS discharge power, and $C^{PV}$ and $C^{DS}$ are their respective operating costs. The parameter $S_b$ is the base power used to convert per-unit power quantities into physical units. Finally, network losses are penalized by $\epsilon^{loss}$, with $R_{i,j}$ denoting the resistance of line $(i,j)\in\mathcal{L}_{e}$ and $l_{i,j,t}$ its squared current magnitude. The objective function is subject to the EC network and DER operational constraints presented in the following subsections.
\begin{subequations}\label{EC_power_flow_Eqs}
\begin{align}
&\sum_{(i,j)\in\mathcal{L}_e}p_{i,j,t}-\sum_{(j,i)\in\mathcal{L}_e}\left(p_{j,i,t}-R_{j,i}l_{j,i,t}\right)=
\begin{cases}
\Delta p_{i,t},&i\in\mathcal{B}_e^{A},\\ 
\kappa^{bg}_{i,t}-\kappa^{sg}_{i,t},&i\in\mathcal{B}_e^{ref},\\
0 & \text{otherwise},
\end{cases}\qquad &&\forall i\in\mathcal{B}_e,\,t\in\mathcal{T} \label{eq:EC_P}\\
&\sum_{(i,j)\in\mathcal{L}_e}q_{i,j,t}-\sum_{(j,i)\in\mathcal{L}_e}\left(q_{j,i,t}-X_{j,i}l_{j,i,t}\right)=q^{bg}_{i,t}-\frac{QL_{i,t}}{S_b}\qquad &&\forall i\in\mathcal{B}_e,\,t\in\mathcal{T} \label{eq:EC_Q}\\
&\sum_{i\in\mathcal{B}_e^{A}}loss_{i,t}=\sum_{(i,j)\in\mathcal{L}_e}R_{i,j}l_{i,j,t}\qquad &&\forall t\in\mathcal{T} \label{eq:EC_loss}\\
&v_{j,t}=v_{i,t}-2\left(R_{i,j}p_{i,j,t}+X_{i,j}q_{i,j,t}\right)+\left(R_{i,j}^{2}+X_{i,j}^{2}\right)l_{i,j,t}\qquad &&\forall(i,j)\in\mathcal{L}_e,\,t\in\mathcal{T} \label{eq:EC_voltage}\\
&p_{i,j,t}^{2}+q_{i,j,t}^{2}\leq l_{i,j,t}v_{i,t}\qquad &&\forall(i,j)\in\mathcal{L}_e,\,t\in\mathcal{T} \label{eq:EC_SOC}\\
&p_{i,j,t}^{2}+q_{i,j,t}^{2}\leq\left(\frac{S^{max}_{i,j}}{S_b}\right)^{2}\qquad &&\forall(i,j)\in\mathcal{L}_e,\,t\in\mathcal{T} \label{eq:EC_line}\\
&0\leq\kappa^{sg}_{i,t}\leq\frac{P^{SG,max}_{i}}{S_b}\qquad &&\forall i\in\mathcal{B}_e,\,t\in\mathcal{T} \label{eq:EC_sg}\\
&0\leq\kappa^{bg}_{i,t}\leq\frac{P^{BG,max}_{i}}{S_b}\qquad &&\forall i\in\mathcal{B}_e,\,t\in\mathcal{T} \label{eq:EC_bg}\\
&-\frac{P^{SG,max}_{i}}{S_b}\leq q^{bg}_{i,t}\leq\frac{P^{SG,max}_{i}}{S_b}\qquad &&\forall i\in\mathcal{B}_e,\,t\in\mathcal{T} \label{eq:EC_qbg}\\
&V^{min,2}_{i}\leq v_{i,t}\leq V^{max,2}_{i}\qquad &&\forall i\in\mathcal{B}_e,\,t\in\mathcal{T} \label{eq:EC_vlimit}\\
&v_{i,t}=1\qquad &&\forall i\in\mathcal{B}_e^{ref},\,t\in\mathcal{T}. \label{eq:EC_ref}
\end{align}
\end{subequations}

Equations~\eqref{eq:EC_P}--\eqref{eq:EC_ref} define the electrical operation of the EC DN. Equations~\eqref{eq:EC_P} and \eqref{eq:EC_Q} impose the nodal active- and reactive-power balances, where $\Delta p_{i,t}$ represents the net active-power injection at user buses $i\in\mathcal{B}_e^{A}$, $\kappa^{bg}_{i,t}$ and $\kappa^{sg}_{i,t}$ represent power exchanges with the upstream grid at $i\in\mathcal{B}_e^{ref}$, and $q^{bg}_{i,t}$ and $QL_{i,t}$ account for reactive-power exchange and demand. Equation~\eqref{eq:EC_loss} computes network losses $loss_{i,t}$ from the line resistances $R_{i,j}$ and squared current magnitudes $l_{i,j,t}$. Equations~\eqref{eq:EC_voltage}--\eqref{eq:EC_SOC} describe the DistFlow voltage relation and its SOCR using the active and reactive line flows $p_{i,j,t}$ and $q_{i,j,t}$, line reactance $X_{i,j}$, squared voltage magnitude $v_{i,t}$, and current magnitude. Equation~\eqref{eq:EC_line} limits the apparent power flow according to the line capacity $S^{max}_{i,j}$, while Equations~\eqref{eq:EC_sg}--\eqref{eq:EC_qbg} bound the active and reactive exchanges using $P^{SG,max}_{i}$ and $P^{BG,max}_{i}$. Finally, Equations~\eqref{eq:EC_vlimit} and \eqref{eq:EC_ref} enforce the voltage limits $V^{min}_{i}$ and $V^{max}_{i}$ and fix the reference-bus voltage. Further details on the DistFlow formulation and its SOCP relaxation are provided in~\cite{6507355}.

\begin{subequations}\label{EC_BESS_Eqs}
\begin{align}
&pv_{i,t}-\frac{PL_{i,t}}{S_b}+ds_{i,t}-ch_{i,t}=\Delta p_{i,t}\qquad &&\forall i\in\mathcal{B}^{A}_{e},\,t\in\mathcal{T} \label{eq:EC_nodal}\\
&0\leq pv_{i,t}\leq\frac{DG_i}{S_b}PV^{max}_{i,t}\qquad &&\forall i\in\mathcal{B}^{A}_{e},\,t\in\mathcal{T} \label{eq:EC_pv}\\
&soc_{i,1}=SOC^{init}\frac{BT_i}{S_b}+\eta ch_{i,1}-\frac{ds_{i,1}}{\eta}\qquad &&\forall i\in\mathcal{B}^{A}_{e} \label{eq:EC_soc1}\\
&soc_{i,t}=soc_{i,t-1}+\eta ch_{i,t}-\frac{ds_{i,t}}{\eta}\qquad &&\forall i\in\mathcal{B}^{A}_{e},\,t\in\mathcal{T}\setminus\{1\} \label{eq:EC_soc}\\
&soc_{i,|\mathcal{T}|}=SOC^{end}\frac{BT_i}{S_b}\qquad &&\forall i\in\mathcal{B}^{A}_{e} \label{eq:EC_socend}\\
&SOC^{min}\frac{BT_i}{S_b}\leq soc_{i,t}\leq SOC^{max}\frac{BT_i}{S_b}\qquad &&\forall i\in\mathcal{B}^{A}_{e},\,t\in\mathcal{T} \label{eq:EC_soclimit}\\
&ds_{i,t}\leq\frac{P^{BT,max}_{i}}{S_b}(1-w_{i,t})-\frac{P^{BT,max}_{i}}{S_b}(1-E^{BT}_{i})\qquad &&\forall i\in\mathcal{B}^{A}_{e},\,t\in\mathcal{T} \label{eq:EC_ds}\\
&ch_{i,t}\leq\frac{P^{BT,max}_{i}}{S_b}w_{i,t}\qquad &&\forall i\in\mathcal{B}^{A}_{e},\,t\in\mathcal{T} \label{eq:EC_ch}\\
&w_{i,t}\leq E^{BT}_{i}\qquad &&\forall i\in\mathcal{B}^{A}_{e},\,t\in\mathcal{T} \label{eq:EC_btexist}\\
&w_{i,t}\in\{0,1\}\qquad &&\forall i\in\mathcal{B}^{A}_{e},\,t\in\mathcal{T}. \label{eq:EC_binary}
\end{align}
\end{subequations}
Equations~\eqref{eq:EC_nodal}--\eqref{eq:EC_binary} define the operation of the user-level resources. Equation~\eqref{eq:EC_nodal} establishes the active-power balance at each user bus $i\in\mathcal{B}^{A}_{e}$, where $pv_{i,t}$, $PL_{i,t}$, $ds_{i,t}$, and $ch_{i,t}$ denote PV generation, demand, BESS discharge, and BESS charge, respectively, and $\Delta p_{i,t}$ is the resulting net nodal injection. Equation~\eqref{eq:EC_pv} limits $pv_{i,t}$ according to the installed PV capacity $DG_i$ and the available generation profile $PV^{max}_{i,t}$. Equations~\eqref{eq:EC_soc1}--\eqref{eq:EC_soclimit} describe the BESS state of charge $soc_{i,t}$ using the initial and final levels $SOC^{init}$ and $SOC^{end}$, the bounds $SOC^{min}$ and $SOC^{max}$, the storage capacity $BT_i$, and the efficiency $\eta$. Finally, Equations~\eqref{eq:EC_ds}--\eqref{eq:EC_binary} limit the charging and discharging powers through $P^{BT,max}_{i}$, enforce their mutually exclusive operation with the binary variable $w_{i,t}$, and activate these constraints only when a BESS is installed, as indicated by $E^{BT}_{i}$.

\subsection{MV Flexibility Assessment}\label{MV_model}
Following the same DN notation introduced for the EC model, the MV-DN is represented as a radial directed graph $\mathcal{G}=(\mathcal{B},\mathcal{L})$, where $\mathcal{B}$ denotes the set of MV buses and $\mathcal{L}$ the set of distribution lines, and is operated over the same scheduling horizon $t\in\mathcal{T}$ and time resolution $\Delta t$. The subset $\mathcal{B}^{A}\subseteq\mathcal{B}$ identifies active MV buses that may contain conventional demand and controllable resources, including dispatchable generation, PV generation, and BESS units, while $\mathcal{E}$ denotes the set of ECs connected to the MV-DN at their corresponding interface buses. The MV-DN model determines the network-feasible dispatch of its internal resources and the power exchanges associated with the connected ECs through a DistFlow-based representation analogous to that adopted at the EC level. In addition, the MV operator may activate demand flexibility from internal MV buses and upward or downward flexibility from connected ECs to address network operating requirements. Accordingly, the MV-DN optimization problem determines the operating point that satisfies the network and resource constraints while minimizing the corresponding system operating cost, as formulated below:
\begin{equation}
\begin{aligned}
\min F^{MV}=\;
&\sum_{t\in\mathcal{T}}\sum_{i\in\mathcal{B}}\lambda^{BG}_{t}\kappa^{bg}_{i,t}S_b
+\sum_{t\in\mathcal{T}}\sum_{i\in\mathcal{B}^{A}}\left[C^{a}_{i}(pg_{i,t}S_b)^2+C^{b}_{i}(pg_{i,t}S_b)+C^{c}_{i}\right] +\epsilon^{loss}\sum_{t\in\mathcal{T}}\sum_{(i,j)\in\mathcal{L}}R_{i,j}l_{i,j,t}\\
&+\sum_{t\in\mathcal{T}}\sum_{i\in\mathcal{B}^{A}}\left(C^{PV}pv_{i,t}+C^{DS}ds_{i,t}\right)S_b +C^{flex}\sum_{t\in\mathcal{T}}\sum_{i\in\mathcal{B}^{A}}\left(fx^-_{i,t}+fx^+_{i,t}\right)S_b\\
&+\sum_{t\in\mathcal{T}}\sum_{i\in\mathcal{B}^{EC}}\left[C^{flex}\left(fx^{-EC}_{i,t}+fx^{+EC}_{i,t}\right)S_b+C^{act}\left(y^{-EC}_{i,t}+y^{+EC}_{i,t}\right)\right]\\
&+C^{cut}\sum_{t\in\mathcal{T}}\sum_{i\in\mathcal{B}^{A}}pv^{cut}_{i,t}S_b
+C^{S}\sum_{t\in\mathcal{T}}\sum_{(i,j)\in\mathcal{L}}s^{fx}_{i,j,t}S_b .
\end{aligned}
\label{eq:MV_obj}
\end{equation}

The objective function in \eqref{eq:MV_obj} comprises: i) the cost of energy purchased from the upstream grid, where $\kappa^{bg}_{i,t}$ is the power imported at bus $i\in\mathcal{B}$ and $\lambda^{BG}_{t}$ is the corresponding electricity price; ii) the operating cost of local conventional generation $pg_{i,t}$ at buses $i\in \mathcal{B}^{A}$, represented by the quadratic cost coefficients $C^{a}_{i}$, $C^{b}_{i}$, and $C^{c}_{i}$; iii) the network-loss cost; iv) the operating costs of local PV generation and BESS discharge; v) the cost of upward and downward demand flexibility at conventional MV buses, represented by $fx^-_{i,t}$ and $fx^+_{i,t}$ and valued through $C^{flex}$; vi) the flexibility provided by each connected EC $i\in\mathcal{E}$, where $fx^{-EC}_{i,t}$ and $fx^{+EC}_{i,t}$ denote the corresponding downward and upward flexibility quantities, while the binary variables $y^{-EC}_{i,t}$ and $y^{+EC}_{i,t}$ indicate their activation, with $C^{flex}$ and $C^{act}$ representing the associated flexibility and activation costs; vii) the cost of PV curtailment $pv^{cut}_{i,t}$, weighted by $C^{cut}$; and viii) the use of additional line capacity $s^{fx}_{i,j,t}$, penalized by $C^{S}$. In this model, upward flexibility means increased demand, and downward flexibility means reduced demand, allowing flexibility to be activated before line loading reaches its full thermal limit.
\begin{subequations}\label{MV_operation_Eqs}
\begin{align}
&\sum_{(i,j)\in\mathcal{L}}p_{i,j,t}-\sum_{(j,i)\in\mathcal{L}}\left(p_{j,i,t}-R_{j,i}l_{j,i,t}\right)=
\begin{cases}
\Delta p_{i,t},&i\in\mathcal{B}^{A},\\
\kappa^{sg}_{i,t}-\kappa^{bg}_{i,t}+\Delta fx^{EC}_{i,t},&i\in\mathcal{B}^{EC},\\
\kappa^{bg}_{i,t}-\kappa^{sg}_{i,t},&i\in\mathcal{B}^{ref},\\
0,&\text{otherwise},
\end{cases}
\qquad &&\forall i\in\mathcal{B},\,t\in\mathcal{T} \label{eq:MV_P}\\
&\Delta fx^{EC}_{i,t}=fx^{-EC}_{i,t}-fx^{+EC}_{i,t}\qquad &&\forall i\in\mathcal{B}^{EC},\,t\in\mathcal{T} \label{eq:MV_EC_flex_net}\\
&\sum_{(i,j)\in\mathcal{L}}q_{i,j,t}-\sum_{(j,i)\in\mathcal{L}}\left(q_{j,i,t}-X_{j,i}l_{j,i,t}\right)=q^{bg}_{i,t}-\frac{QL_{i,t}}{S_b}\qquad &&\forall i\in\mathcal{B},\,t\in\mathcal{T} \label{eq:MV_Q}\\
&pg_{i,t}-\frac{PL_{i,t}}{S_b}+fx^-_{i,t}-fx^+_{i,t}+ds_{i,t}-ch_{i,t}+pv_{i,t}=\Delta p_{i,t}\qquad &&\forall i\in\mathcal{B}^{A},\,t\in\mathcal{T} \label{eq:MV_nodal}\\
&\sum_{i\in\mathcal{B}^{A}}loss_{i,t}=\sum_{(i,j)\in\mathcal{L}}R_{i,j}l_{i,j,t}\qquad &&\forall t\in\mathcal{T} \label{eq:MV_loss}\\
&v_{j,t}=v_{i,t}-2\left(R_{i,j}p_{i,j,t}+X_{i,j}q_{i,j,t}\right)+\left(R_{i,j}^{2}+X_{i,j}^{2}\right)l_{i,j,t}\qquad &&\forall(i,j)\in\mathcal{L},\,t\in\mathcal{T} \label{eq:MV_voltage}\\
&p_{i,j,t}^{2}+q_{i,j,t}^{2}\leq l_{i,j,t}v_{i,t}\qquad &&\forall(i,j)\in\mathcal{L},\,t\in\mathcal{T} \label{eq:MV_SOC}\\
&p_{i,j,t}^{2}+q_{i,j,t}^{2}\leq\left(\frac{\rho^{cong}S^{max}_{i,j}}{S_b}+s^{fx}_{i,j,t}\right)^2\qquad &&\forall(i,j)\in\mathcal{L},\,t\in\mathcal{T} \label{eq:MV_line}\\
&0\leq s^{fx}_{i,j,t}\leq\rho^{fx}\frac{S^{max}_{i,j}}{S_b}\qquad &&\forall(i,j)\in\mathcal{L},\,t\in\mathcal{T} \label{eq:MV_lineflex}\\
&V^{min,2}_{i}\leq v_{i,t}\leq V^{max,2}_{i}\qquad &&\forall i\in\mathcal{B},\,t\in\mathcal{T} \label{eq:MV_vlimit}\\
&v_{i,t}=V^{ref,2}\qquad &&\forall i\in\mathcal{B}^{ref},\,t\in\mathcal{T}. \label{eq:MV_ref}
\end{align}
\end{subequations}

Equations~\eqref{eq:MV_P}--\eqref{eq:MV_ref} define the electrical operation of the MV-DN. Equation~\eqref{eq:MV_P} imposes the active-power balance at each bus, where $\Delta p_{i,t}$ represents the net injection at active MV buses, $\kappa^{sg}_{i,t}$ and $\kappa^{bg}_{i,t}$ represent the baseline power exchange of the EC connected at bus $i\in\mathcal{B}^{EC}$, and $\Delta fx^{EC}_{i,t}$ accounts for the corresponding net EC flexibility defined in Equation~\eqref{eq:MV_EC_flex_net} from $fx^{-EC}_{i,t}$ and $fx^{+EC}_{i,t}$. At the reference bus, $\kappa^{bg}_{i,t}$ and $\kappa^{sg}_{i,t}$ represent the power imported from and exported to the upstream grid. Equation~\eqref{eq:MV_Q} imposes the reactive-power balance through $q^{bg}_{i,t}$ and $QL_{i,t}$, while Equation~\eqref{eq:MV_nodal} defines $\Delta p_{i,t}$ from conventional generation $pg_{i,t}$, demand $PL_{i,t}$, local flexibility $fx^-_{i,t}$ and $fx^+_{i,t}$, BESS discharge $ds_{i,t}$ and charge $ch_{i,t}$, and PV generation $pv_{i,t}$. Equation~\eqref{eq:MV_loss} computes network losses $loss_{i,t}$ from $R_{i,j}$ and $l_{i,j,t}$. Equations~\eqref{eq:MV_voltage} and \eqref{eq:MV_SOC} describe the DistFlow voltage relation and its SOCR using $p_{i,j,t}$, $q_{i,j,t}$, $R_{i,j}$, $X_{i,j}$, $v_{i,t}$, and $l_{i,j,t}$. Equation~\eqref{eq:MV_line} limits the apparent power flow according to the congestion threshold $\rho^{cong}S^{max}_{i,j}$ and the additional line-capacity variable $s^{fx}_{i,j,t}$, whose maximum admissible value is defined by $\rho^{fx}$ in Equation~\eqref{eq:MV_lineflex}. Finally, Equations~\eqref{eq:MV_vlimit} and \eqref{eq:MV_ref} enforce the voltage bounds $V^{min}_{i}$ and $V^{max}_{i}$ and fix the reference-bus voltage at $V^{ref}$.
\begin{subequations}\label{MV_flexibility_Eqs}
\begin{align}
&0\leq fx^-_{i,t}\leq\rho^{D}\frac{PL_{i,t}}{S_b}\qquad &&\forall i\in\mathcal{B}^{A},\,t\in\mathcal{T} \label{eq:MV_fxneg}\\
&0\leq fx^+_{i,t}\leq\frac{PL^{max}_{i}-PL_{i,t}}{S_b}\qquad &&\forall i\in\mathcal{B}^{A},\,t\in\mathcal{T} \label{eq:MV_fxpos}\\
&fx^-_{i,t}\leq\frac{PL^{max}_{i}}{S_b}z^{fx}_{i,t}\qquad &&\forall i\in\mathcal{B}^{A},\,t\in\mathcal{T} \label{eq:MV_fxneg_bin}\\
&fx^+_{i,t}\leq\frac{PL^{max}_{i}}{S_b}\left(1-z^{fx}_{i,t}\right)\qquad &&\forall i\in\mathcal{B}^{A},\,t\in\mathcal{T} \label{eq:MV_fxpos_bin}\\
&\sum_{t\in\mathcal{T}}fx^-_{i,t}=\sum_{t\in\mathcal{T}}fx^+_{i,t}\qquad &&\forall i\in\mathcal{B}^{A}. \label{eq:MV_fxbalance}
\end{align}
\end{subequations}

Equations~\eqref{eq:MV_fxneg}--\eqref{eq:MV_fxbalance} define the demand-flexibility operation at buses $i\in\mathcal{B}^{A}$. Equation~\eqref{eq:MV_fxneg} limits downward flexibility $fx^-_{i,t}$ to a fraction $\rho^{D}$ of the baseline demand $PL_{i,t}$, while Equation~\eqref{eq:MV_fxpos} bounds upward flexibility $fx^+_{i,t}$ by the remaining demand headroom up to $PL^{max}_{i}$. Equations~\eqref{eq:MV_fxneg_bin} and \eqref{eq:MV_fxpos_bin} use the binary variable $z^{fx}_{i,t}$ to prevent simultaneous activation of upward and downward flexibility. Finally, Equation~\eqref{eq:MV_fxbalance} enforces energy neutrality over the scheduling horizon by requiring the total downward and upward flexibility provided at each bus to be equal.
\begin{subequations}\label{MV_EC_flexibility_Eqs}
\begin{align}
&0\leq fx^{-EC}_{i,t}\leq\frac{Fx^{-EC,max}_{i,t}}{S_b}y^{-EC}_{i,t}\qquad &&\forall i\in\mathcal{B}^{EC},\,t\in\mathcal{T} \label{eq:MV_EC_neg}\\
&0\leq fx^{+EC}_{i,t}\leq\frac{Fx^{+EC,max}_{i,t}}{S_b}y^{+EC}_{i,t}\qquad &&\forall i\in\mathcal{B}^{EC},\,t\in\mathcal{T} \label{eq:MV_EC_pos}\\
&y^{-EC}_{i,t}+y^{+EC}_{i,t}\leq1\qquad &&\forall i\in\mathcal{B}^{EC},\,t\in\mathcal{T} \label{eq:MV_EC_direction}\\
&\sum_{t\in\mathcal{T}}fx^{-EC}_{i,t}=\sum_{t\in\mathcal{T}}fx^{+EC}_{i,t}\qquad &&\forall i\in\mathcal{B}^{EC}. \label{eq:MV_EC_balance}
\end{align}
\end{subequations}

Equations~\eqref{eq:MV_EC_neg}--\eqref{eq:MV_EC_balance} define the flexibility that can be activated from the ECs connected at buses $i\in\mathcal{B}^{EC}$. Equations~\eqref{eq:MV_EC_neg} and \eqref{eq:MV_EC_pos} bound the downward and upward EC flexibility, $fx^{-EC}_{i,t}$ and $fx^{+EC}_{i,t}$, by the corresponding available limits $Fx^{-EC,max}_{i,t}$ and $Fx^{+EC,max}_{i,t}$. The binary variables $y^{-EC}_{i,t}$ and $y^{+EC}_{i,t}$ determine whether each flexibility direction is activated; Equation~\eqref{eq:MV_EC_direction} prevents simultaneous activation in both directions, and Equation~\eqref{eq:MV_EC_balance} enforces the flexibility balance over the scheduling horizon. Note that the flexibility quantities obtained in this stage are needed to determine the activation variables and ensure a feasible MV-network response, but they are not transferred to the subsequent coordination stage; only the resulting activation pattern is retained.

\begin{subequations}\label{MV_generation_Eqs}
\begin{align}
&pv^{cut}_{i,t}=\frac{DG_i}{S_b}PV^{max}_{i,t}-pv_{i,t}
&&\forall i\in\mathcal{B}^{A},\,t\in\mathcal{T}
\label{eq:MV_pvcut}\\
&0\leq pg_{i,t}\leq\frac{PG^{max}_{i}}{S_b}
&&\forall i\in\mathcal{B}^{A},\,t\in\mathcal{T}
\label{eq:MV_pg}\\
&z^{fx}_{i,t}\in\{0,1\}
&&\forall i\in\mathcal{B}^{A},\,t\in\mathcal{T}
\label{eq:MV_binary}\\
&y^{-EC}_{i,t},y^{+EC}_{i,t}\in\{0,1\}
&&\forall i\in\mathcal{B}^{EC},\,t\in\mathcal{T}.
\label{eq:MV_EC_binary}
\end{align}
\end{subequations}

Equations~\eqref{eq:MV_pvcut}--\eqref{eq:MV_EC_binary} introduce the additional constraints associated with generation and flexibility activation in the MV-DN. Equation~\eqref{eq:MV_pvcut} defines PV curtailment $pv^{cut}_{i,t}$ as the difference between available and dispatched PV generation, while Equation~\eqref{eq:MV_pg} limits conventional generation $pg_{i,t}$ to its maximum capacity $PG^{max}_{i}$. Equations~\eqref{eq:MV_binary} and \eqref{eq:MV_EC_binary} define the binary domains of the flexibility activation variables $z^{fx}_{i,t}$ at conventional MV buses and $y^{-EC}_{i,t}$ and $y^{+EC}_{i,t}$ at EC connection buses, respectively. The remaining constraints governing PV generation, power exchanges with the upstream grid, and BESS operation follow the same formulations introduced for the EC model in Equations~\eqref{eq:EC_pv}, \eqref{eq:EC_sg}--\eqref{eq:EC_qbg}, and \eqref{eq:EC_soc1}--\eqref{eq:EC_binary}, respectively.

\subsection{Bilevel Model}
The bilevel coordination model builds on the EC baseline and MV flexibility-assessment formulations introduced in Sections~\ref{EC_baseline_model} and~\ref{MV_model}, respectively, with the modifications needed to couple both decision levels, while treating the activation variables obtained in Stage~2 as fixed parameters. In this setting, the MV-DN acts as the leader and determines the flexibility remuneration $\lambda^{fx}_{e,t}$ for the ECs, whereas the EC layer acts as the follower and determines the resulting flexibility response in the required direction according to its available flexibility, DER operation, and internal operating costs. Because the bilevel formulation retains most of the network and resource constraints introduced in previous sections, the following development uses compact representations of the EC and MV-DN models and explicitly presents only the terms and constraints modified or added for bilevel coordination. Accordingly, the upper-level MV-DN problem is represented as follows:
\begin{equation}
\begin{aligned}
\min_{\mathbf{x},\,\lambda^{fx}_{e,t}}\quad
&F^{MV}(\mathbf{x})
+\sum_{e\in\mathcal{E}}\sum_{t\in\mathcal{T}}
\lambda^{fx}_{e,t}
\left(\mathcal{F}^-_{e,t}+\mathcal{F}^+_{e,t}\right)S_b\\
\text{s.t.}\quad
&\widetilde{\mathcal{G}}^{1}(\mathbf{x},\boldsymbol{\mathcal F}) ,\mathcal{G}^{2}(\mathbf{x}),\widetilde{\mathcal{G}}^{3}(\mathbf{x};\mathbf{Y}),
\end{aligned}
\label{eq:MV_leader_compact}
\end{equation}

In Equation~\eqref{eq:MV_leader_compact}, $\mathbf{x}$ collects the MV-DN operating variables introduced in Section~\ref{MV_model}, while $\lambda^{fx}_{e,t}$ is added as the leader's decision variable and represents the flexibility remuneration offered to EC $e$ at time $t$. Accordingly, the MV-DN objective extends the original operating cost $F^{MV}(\mathbf{x})$ by including the remuneration associated with the aggregate EC flexibility response, represented by $\mathcal{F}^{-}_{e,t}$ and $\mathcal{F}^{+}_{e,t}$. These quantities are lower-level variables determined by the EC response and aggregate the individual flexibility provided by each community's members, since the MV-DN interacts with each EC through its aggregate response. The constraint set is divided into three groups according to how the Stage~2 formulation is modified. First, $\widetilde{\mathcal{G}}^{1}$ contains the MV network constraints, including the power-balance equations through which the aggregate EC flexibility enters the MV-DN operation. Second, $\mathcal{G}^{2}$ retains the operating constraints of the conventional MV flexibility resources, which remain unchanged from the Stage~2 formulation. Finally, $\widetilde{\mathcal{G}}^{3}$ includes the constraints affected by the EC activation parameters $\mathbf{Y}$, which fix whether upward or downward flexibility is enabled for each EC and time period according to the activation pattern obtained in Stage~2.

For the follower EC problem, we modify the baseline formulation introduced in Section~\ref{EC_baseline_model} to incorporate the flexibility response to the remuneration determined by the upper level. Using the same compact notation, the resulting lower-level problem for each EC $e\in\mathcal{E}$ is written as follows:
\begin{equation}
\begin{aligned}
\min \quad 
&F_e+\sum_{t\in\mathcal{T}}\sum_{i\in\mathcal{B}^{A}_{e}}C^{flex}_{i,t}\left(fx^-_{i,t}+fx^+_{i,t}\right)S_b
-\sum_{t\in\mathcal{T}}\lambda^{fx}_{e,t}\left(\mathcal{F}^-_{e,t}+\mathcal{F}^+_{e,t}\right)S_b\\
\text{s.t.}\quad
&\mathcal{H}^1_{e},\widetilde{\mathcal{H}}^2_{e},\mathcal{H}^{fx}_{e},
\end{aligned}
\label{eq:EC_follower_compact}
\end{equation}

The objective function in Equation~\eqref{eq:EC_follower_compact} extends the baseline operating cost $F_e$ by incorporating the cost and remuneration associated with demand flexibility. The term $C^{flex}_{i,t}$ represents the individual cost of modifying the preferred demand profile of user $i$. This cost depends on the user's peak demand and available PV and BESS capacity, so users with greater DER capacity relative to their demand are assigned a lower flexibility cost and, consequently, a greater willingness to modify their consumption. The last term represents the remuneration received from the MV-DN, where $\lambda^{fx}_{e,t}$ is the flexibility price determined by the upper level and therefore enters the follower problem as a parameter. For compactness, this remuneration is expressed in terms of the aggregate downward and upward EC flexibility, $\mathcal{F}^{-}_{e,t}$ and $\mathcal{F}^{+}_{e,t}$, which correspond to the sum of the individual flexibility responses within the community.

The follower constraints are grouped into $\mathcal{H}^{1}_{e}$, which retains the EC network constraints unchanged from the baseline formulation, $\widetilde{\mathcal{H}}^{2}_{e}$, which contains the baseline operating constraints affected by the introduction of flexibility, and $\mathcal{H}^{fx}_{e}$, which includes the additional constraints required to model the flexibility response. In particular, the user active-power balance in $\widetilde{\mathcal{H}}^{2}_{e}$ is modified as
\begin{equation}
pv_{i,t}-\frac{PL_{i,t}}{S_b}+ds_{i,t}-ch_{i,t}+fx^-_{i,t}-fx^+_{i,t}=\Delta p_{i,t},
\qquad \forall i\in\mathcal{B}^{A}_{e},\,t\in\mathcal{T},
\label{eq:EC_flex_nodal}
\end{equation}
where $fx^{-}_{i,t}$ and $fx^{+}_{i,t}$ represent the downward and upward demand adjustments, respectively, while $\mathcal{H}^{fx}_{e}$ defines the flexibility operation as
\begin{subequations}\label{EC_follower_flex_Eqs}
\begin{align}
&0\leq fx^-_{i,t}\leq\rho^{D}\frac{PL_{i,t}}{S_b}Y^-_{e,t}
\qquad &&\forall i\in\mathcal{B}^{A}_{e},\,t\in\mathcal{T}, \label{eq:EC_follower_fxneg}\\
&0\leq fx^+_{i,t}\leq\frac{PL^{max}_{i}-PL_{i,t}}{S_b}Y^+_{e,t}
\qquad &&\forall i\in\mathcal{B}^{A}_{e},\,t\in\mathcal{T}, \label{eq:EC_follower_fxpos}\\
&\sum_{t\in\mathcal{T}}fx^-_{i,t}=\sum_{t\in\mathcal{T}}fx^+_{i,t}
\qquad &&\forall i\in\mathcal{B}^{A}_{e}, \label{eq:EC_follower_balance}\\
&\mathcal{F}^-_{e,t}=\sum_{i\in\mathcal{B}^{A}_{e}}fx^-_{i,t},
\qquad
\mathcal{F}^+_{e,t}=\sum_{i\in\mathcal{B}^{A}_{e}}fx^+_{i,t}
\qquad &&\forall t\in\mathcal{T}.
\label{eq:EC_follower_aggregate}
\end{align}
\end{subequations}
Equations~\eqref{eq:EC_follower_fxneg} and~\eqref{eq:EC_follower_fxpos} bound individual downward and upward flexibility based on the available demand adjustment and the activation parameters $Y^{-}_{e,t}$ and $Y^{+}_{e,t}$ transferred from Stage~2. Equation~\eqref{eq:EC_follower_balance} preserves the user's total energy consumption over the scheduling horizon by requiring downward and upward adjustments to balance, while Equation~\eqref{eq:EC_follower_aggregate} aggregates the individual responses into the community-level flexibility quantities the MV-DN observes.

The upper- and lower-level problems can now be combined into the complete bilevel coordination formulation, where the upper level optimizes its operating decisions and flexibility remuneration while each EC determines its operational response to the remuneration signal subject to its network, resource, and flexibility constraints. The formulation adopts the optimistic bilevel convention, whereby, when multiple optimal lower-level solutions exist, the one that minimizes the upper-level objective is selected \cite{dempe2002foundations}. The complete bilevel problem is therefore written as
\begin{equation}
\label{Bilevel_compact}
\left.
\begin{aligned}
\min_{\mathbf{x},\,\lambda^{fx}_{e,t}}\quad
&F^{MV}(\mathbf{x})+\sum_{e\in\mathcal{E}}\sum_{t\in\mathcal{T}}\lambda^{fx}_{e,t}\left(\mathcal{F}^{-}_{e,t}+\mathcal{F}^{+}_{e,t}\right)S_b\\[1mm]
\text{s.t.}\quad
&\widetilde{\mathcal{G}}^{1},\mathcal{G}^{2},\widetilde{\mathcal{G}}^{3},\\
&\sum_{(i,j)\in\mathcal{L}}p_{i,j,t}-\sum_{(j,i)\in\mathcal{L}}\left(p_{j,i,t}-R_{j,i}l_{j,i,t}\right)
=\kappa^{sg}_{e,t}-\kappa^{bg}_{e,t}
,
\quad \forall i\in\mathcal{B}^{EC},\,t\in\mathcal{T},\\[1mm]
&\mathbf{y}_{e}\in\arg\min_{\mathbf{y}_{e}}\left\{
F_e(\mathbf{y}_{e})
+\sum_{t\in\mathcal{T}}\sum_{i\in\mathcal{B}^{A}_{e}}C^{flex}_{i,t}\left(fx^{-}_{i,t}+fx^{+}_{i,t}\right)S_b
-\sum_{t\in\mathcal{T}}\lambda^{fx}_{e,t}
\left(\mathcal{F}^{-}_{e,t}+\mathcal{F}^{+}_{e,t}\right)S_b:\right.\\
&\hspace{18mm}\mathcal{H}^{1}_{e},\widetilde{\mathcal{H}}^{2}_{e},\mathcal{H}^{fx}_{e},\\
&\hspace{18mm}pv_{i,t}-\frac{PL_{i,t}}{S_b}+ds_{i,t}-ch_{i,t}
+fx^{-}_{i,t}-fx^{+}_{i,t}
=\Delta p_{i,t},
\quad \forall i\in\mathcal{B}^{A}_{e},\,t\in\mathcal{T},\\
&\hspace{18mm}\left.
\mathcal{F}^{-}_{e,t}=\sum_{i\in\mathcal{B}^{A}_{e}}fx^{-}_{i,t},
\qquad
\mathcal{F}^{+}_{e,t}=\sum_{i\in\mathcal{B}^{A}_{e}}fx^{+}_{i,t}
\right\},\quad \forall e\in\mathcal{E},\\[1mm]
&\mathbf{x}\in\mathcal{X},\qquad \mathbf{y}_{e}\in\mathcal{X}_{e}.
\end{aligned}
\right\}
\tag{BL}
\end{equation}

Note that the active-power balance of the MV-DN at the EC connection buses is stated explicitly in the bilevel formulation because the physical effect of the EC flexibility enters through the resulting net power exchange, $\kappa^{sg}_{e,t}-\kappa^{bg}_{e,t}$, while the aggregate flexibility quantities $\mathcal{F}^{-}_{e,t}$ and $\mathcal{F}^{+}_{e,t}$ appear in the upper-level objective only to account for the corresponding flexibility remuneration.

\subsection{Internal EC Allocation and Local Market}
Once the bilevel coordination problem has been solved, the physical operation of each EC is fixed, and the resulting community-level energy and flexibility schedules are transferred to the internal allocation stage. Therefore, PV generation, BESS charging and discharging, demand flexibility, network losses, and the EC--MV exchanges obtained in the bilevel stage are treated as fixed parameters, denoted by $\hat{pv}_{i,t}$, $\hat{ch}_{i,t}$, $\hat{ds}_{i,t}$, $\hat{fx}^{-}_{i,t}$, $\hat{fx}^{+}_{i,t}$, $\widehat{loss}_{i,t}$, $\hat{\kappa}^{bg}_{i,t}$, and $\hat{\kappa}^{sg}_{i,t}$, respectively. The internal market then allocates the collective energy resources among the EC members according to the participation coefficients $\beta_i^e$ and determines the corresponding internal and external energy exchanges as follows:

\begin{subequations}\label{EC_internal_market_Eqs}
\begin{align}
&P^{pool}_{e,t}=\sum_{j\in\mathcal{B}^{A}_{e}}\left(\hat{pv}_{j,t}+\hat{ds}_{j,t}\right)\qquad &&\forall e\in\mathcal{E},\,t\in\mathcal{T} \label{eq:EC_pool}\\
&\Delta p^{mk,e}_{i,t}=\beta_i^e P^{pool}_{e,t}-\frac{PL_{i,t}}{S_b}-\hat{ch}_{i,t}+\hat{fx}^{-}_{i,t}-\hat{fx}^{+}_{i,t}\qquad &&\forall i\in\mathcal{B}^{A}_{e},\,e\in\mathcal{E},\,t\in\mathcal{T} \label{eq:EC_market_dp}\\
&\Delta p^{+,e}_{i,t}=p^{sg,e}_{i,t}+p^{sm,e}_{i,t}\qquad &&\forall i\in\mathcal{B}^{A}_{e},\,e\in\mathcal{E},\,t\in\mathcal{T} \label{eq:EC_market_pos}\\
&\Delta p^{-,e}_{i,t}=p^{bg,e}_{i,t}+p^{bm,e}_{i,t}\qquad &&\forall i\in\mathcal{B}^{A}_{e},\,e\in\mathcal{E},\,t\in\mathcal{T} \label{eq:EC_market_neg}\\
&\Delta p^{mk,e}_{i,t}=\Delta p^{+,e}_{i,t}-\Delta p^{-,e}_{i,t}+\widehat{loss}_{i,t}\qquad &&\forall i\in\mathcal{B}^{A}_{e},\,e\in\mathcal{E},\,t\in\mathcal{T} \label{eq:EC_market_balance}\\
&\Delta p^{+,e}_{i,t}\leq M y^e_{i,t}\qquad &&\forall i\in\mathcal{B}^{A}_{e},\,e\in\mathcal{E},\,t\in\mathcal{T} \label{eq:EC_market_pos_bin}\\
&\Delta p^{-,e}_{i,t}\leq M\left(1-y^e_{i,t}\right)\qquad &&\forall i\in\mathcal{B}^{A}_{e},\,e\in\mathcal{E},\,t\in\mathcal{T} \label{eq:EC_market_neg_bin}\\
&\sum_{i\in\mathcal{B}^{A}_{e}}p^{sg,e}_{i,t}=\sum_{j\in\mathcal{B}^{ref}_{e}}\hat{\kappa}^{sg}_{j,t}\qquad &&\forall e\in\mathcal{E},\,t\in\mathcal{T} \label{eq:EC_market_sg}\\
&\sum_{i\in\mathcal{B}^{A}_{e}}p^{bg,e}_{i,t}=\sum_{j\in\mathcal{B}^{ref}_{e}}\hat{\kappa}^{bg}_{j,t}\qquad &&\forall e\in\mathcal{E},\,t\in\mathcal{T} \label{eq:EC_market_bg}\\
&\sum_{i\in\mathcal{B}^{A}_{e}}p^{sm,e}_{i,t}=\sum_{i\in\mathcal{B}^{A}_{e}}p^{bm,e}_{i,t}\qquad &&\forall e\in\mathcal{E},\,t\in\mathcal{T} \label{eq:EC_market_internal}\\
&y^e_{i,t}\in\{0,1\}\qquad &&\forall i\in\mathcal{B}^{A}_{e},\,e\in\mathcal{E},\,t\in\mathcal{T}. \label{eq:EC_market_binary}
\end{align}
\end{subequations}

Equations~\eqref{eq:EC_pool}--\eqref{eq:EC_market_binary} determine the internal allocation of the coordinated EC operation. Equation~\eqref{eq:EC_pool} defines the collective energy pool $P^{pool}_{e,t}$ from the fixed PV generation $\hat{pv}_{j,t}$ and BESS discharge $\hat{ds}_{j,t}$. Equation~\eqref{eq:EC_market_dp} allocates this pool among users through the participation coefficient $\beta_i^e$ and determines their market net position $\Delta p^{mk,e}_{i,t}$ after accounting for demand $PL_{i,t}$, BESS charging $\hat{ch}_{i,t}$, and the fixed downward and upward flexibility actions $\hat{fx}^{-}_{i,t}$ and $\hat{fx}^{+}_{i,t}$. Equations~\eqref{eq:EC_market_pos}--\eqref{eq:EC_market_balance} decompose this position into positive and negative components $\Delta p^{+,e}_{i,t}$ and $\Delta p^{-,e}_{i,t}$, where $p^{sg,e}_{i,t}$ and $p^{bg,e}_{i,t}$ represent sales to and purchases from the external grid, $p^{sm,e}_{i,t}$ and $p^{bm,e}_{i,t}$ represent sales and purchases within the local market, and $\widehat{loss}_{i,t}$ corresponds to the fixed allocation of network losses. Equations~\eqref{eq:EC_market_pos_bin} and \eqref{eq:EC_market_neg_bin} use the binary variable $y^e_{i,t}$ and the sufficiently large parameter $M$ to prevent simultaneous positive and negative market positions. Finally, Equations~\eqref{eq:EC_market_sg} and \eqref{eq:EC_market_bg} preserve the aggregate EC--MV exchanges $\hat{\kappa}^{sg}_{j,t}$ and $\hat{\kappa}^{bg}_{j,t}$ determined in the bilevel stage, while Equation~\eqref{eq:EC_market_internal} ensures that total internal sales and purchases are balanced within each EC.

\section{Solution Methodology} \label{Solution_methodology}
This section presents the solution methodology for the bilevel coordination problem in \eqref{Bilevel_compact}. First, we introduce an exact LBBD approach that preserves the complete lower-level EC formulation and enforces follower optimality without convexifying the discrete EC decisions. Then, we propose a scalable variant to reduce the computational burden through a linearized representation of the EC networks and a piecewise McCormick relaxation of the price--flexibility bilinear terms.

\subsection{Exact LBBD solution approach}
The bilevel problem in \eqref{Bilevel_compact} cannot be directly reformulated using conventional KKT-based approaches, as the lower-level EC problems are non-convex due to discrete operational decisions. Similarly, classical Benders decomposition is not directly applicable because it relies on dual information from continuous convex subproblems. To address bilevel problems with mixed-integer followers, several solution strategies have been developed, including branch-and-cut methods, single-level reformulations, and decomposition algorithms \cite{KLEINERT2021100007}. For instance, \cite{zeng2014solving} combines single-level reformulations with a column-and-constraint generation algorithm to solve mixed-integer bilevel linear programs, while \cite{lozano2017value} proposes an exact solution method based on the lower-level value function and an adaptive sampling procedure. Although these approaches preserve lower-level integrality, their direct application to \eqref{Bilevel_compact} is limited by the presence of nonlinear terms and continuous leader decisions, respectively.

In contrast, \cite{mitsos2008global,mitsos2010global} address a more general class of nonlinear bilevel problems through iterative bounding procedures that progressively restrict the relaxed bilevel problem by enforcing follower optimality through parametric upper bounds on the lower-level value function, without relying on classical duality or KKT-based reformulations. The underlying idea of exploiting information from the subproblems to progressively strengthen a relaxation of the original problem is also central to LBBD \cite{hooker2019logicbasedbenders}, which provides a general decomposition framework in which analytical cuts can be derived by exploiting the particular structure of the subproblems. In this context, \cite{nie2017bilevel} identify a relevant structural property, establishing an equivalent characterization of follower optimality when the lower-level feasible region is independent of the leader's decisions. Under this property, follower optimality can be progressively enforced through an exchange procedure that incorporates previously obtained follower solutions into the relaxed bilevel problem.

Building on these methodological foundations, we adopt a solution approach that combines the decomposition principles of LBBD with the treatment of follower optimality in nonlinear bilevel programming. The resulting algorithm decomposes the bilevel problem in \eqref{Bilevel_compact} into a high-point relaxation (HPR), acting as the master problem, and a set of independent follower subproblems (based on the decomposition in \cite{hooker2019logicbasedbenders}), whose optimality is progressively enforced within the HPR through analytical cuts derived from parametric upper bounds on their value functions following the approaches in \cite{mitsos2008global,mitsos2010global,nie2017bilevel}.

In particular, the HPR yields a single-level problem by combining the upper-level model with the primal feasibility constraints of the lower-level problem, while removing the requirement that the EC decisions be optimal responses to the flexibility prices the leader selects. Consequently, any HPR solution is operationally feasible for both decision levels, but the EC operating point obtained at a candidate price ($\lambda^{fx}_{e,t}$) is not necessarily the solution that the corresponding EC would select when independently minimizing its own objective. This optimal follower response is required to obtain a bilevel optimum, which represents the equilibrium between the leader's decision and the follower's corresponding optimal response \cite{dempe2002foundations}. The proposed LBBD algorithm progressively restores lower-level optimality through affine cuts generated by solving the original EC problems at the flexibility prices determined by the HPR. These cuts are iteratively added to the HPR until the EC decisions embedded in its solution satisfy the corresponding follower-optimality conditions. Unlike classical Benders cuts, however, logic-based cuts are not obtained from a generic dual construction and must be derived from the particular structure of the underlying problem \cite{hooker2019logicbasedbenders}. Thus, the main challenge is to construct a valid cut that links the lower-level optimal response to the leader's flexibility-price decisions.

However, as \cite{nie2017bilevel} notes, in some bilevel problems, the lower-level feasible region may remain independent of the upper-level decisions even when the follower objective depends on them. This is precisely the case in \eqref{Bilevel_compact}: the leader variable ($\lambda^{fx}_{e,t}$) enters the EC problem only through its objective function, whereas the EC constraints and, consequently, its feasible region are independent of the selected flexibility price. Therefore, any EC operating point that is feasible for one admissible value of $\lambda^{fx}_{e,t}$ remains feasible for any other admissible price. This property allows a follower solution obtained at a given HPR price to be re-evaluated at alternative leader prices, providing the basis for constructing the proposed follower-optimality cuts.

In particular, this structural property can be used to construct an affine upper bound on the lower-level value function. Let the optimal value of EC $e$ for a given flexibility-price vector $\boldsymbol{\lambda}^{fx}_e$ be defined as

\begin{equation}
\Phi_e(\boldsymbol{\lambda}^{fx}_e)=\min_{\mathbf{y}_e}\left\{F_e(\mathbf{y}_e)-\sum_{t\in\mathcal{T}}\lambda^{fx}_{e,t}\left(\mathcal{F}^{-}_{e,t}+\mathcal{F}^{+}_{e,t}\right)S_b^e: g_e(\mathbf{y}_e)=0; h_e(\mathbf{y}_e)\leq0\right\},
\label{eq:follower_value_function}
\end{equation}

where $\mathbf{y}_e$ collects the EC decision variables and $g_e(\cdot)$ and $h_e(\cdot)$ represent its equality and inequality constraints, respectively. At iteration $k$, the HPR provides a candidate flexibility-price vector $\boldsymbol{\lambda}^{fx,k}_e$, which is fixed in the original EC problem and solved to optimality. Let $\mathbf{y}^{*,k}_e$ denote the resulting optimal EC solution, $\Phi_e^k=\Phi_e(\boldsymbol{\lambda}^{fx,k}_e)$ its objective value, and $\mathcal{F}^{*,k}_{e,t}=\mathcal{F}^{-,*,k}_{e,t}+\mathcal{F}^{+,*,k}_{e,t}$ the corresponding aggregate flexibility response. Since $\mathbf{y}^{*,k}_e$ remains feasible for any admissible $\boldsymbol{\lambda}^{fx}_e$, evaluating this same operating point at a different flexibility price provides an upper bound on the follower value function. Hence,
\begin{equation}
\Phi_e(\boldsymbol{\lambda}^{fx}_e)\leq F_e(\mathbf{y}^{*,k}_e)-\sum_{t\in\mathcal{T}}\lambda^{fx}_{e,t}\mathcal{F}^{*,k}_{e,t}S_b^e.
\label{eq_1_HPR}
\end{equation}

Moreover, because $\mathbf{y}^{*,k}_e$ is optimal at $\boldsymbol{\lambda}^{fx,k}_e$,
\begin{equation}
\Phi_e^k=F_e(\mathbf{y}^{*,k}_e)-\sum_{t\in\mathcal{T}}\lambda^{fx,k}_{e,t}\mathcal{F}^{*,k}_{e,t}S_b^e.
\label{eq_2_HPR}
\end{equation}

Substituting \eqref{eq_2_HPR} into \eqref{eq_1_HPR} yields
\begin{equation}
\Phi_e(\boldsymbol{\lambda}^{fx}_e)\leq \Phi_e^k-\sum_{t\in\mathcal{T}}\mathcal{F}^{*,k}_{e,t}S_b^e\left(\lambda^{fx}_{e,t}-\lambda^{fx,k}_{e,t}\right).
\label{eq_cut_hpr}
\end{equation}

Equation~\eqref{eq_cut_hpr} defines the affine follower-optimality bound generated at iteration $k$. Let $\Phi_e^{\mathrm{HPR}}$ denote the original EC objective function evaluated at the EC variables and flexibility price obtained from the HPR. Since the EC variables satisfy all follower constraints but are not required to minimize this objective within the HPR, $\Phi_e^{\mathrm{HPR}}$ represents a feasible, though not necessarily optimal, follower objective value. Lower-level optimality can therefore be progressively imposed by adding
\begin{equation}
\Phi_e^{\mathrm{HPR}}\leq \Phi_e^k-\sum_{t\in\mathcal{T}}\mathcal{F}^{*,k}_{e,t}S_b^e\left(\lambda^{fx}_{e,t}-\lambda^{fx,k}_{e,t}\right),\qquad \forall e\in\mathcal{E}.
\label{eq:follower_optimality_cut}
\end{equation}

Finally, at the cut-generating price, $\boldsymbol{\lambda}^{fx}_e=\boldsymbol{\lambda}^{fx,k}_e$, the cut forces $\Phi_e^{\mathrm{HPR}}\leq\Phi_e^k$. On the other hand, because the EC solution embedded in the HPR is follower-feasible, its objective value cannot be lower than the follower optimum, i.e., $\Phi_e^{\mathrm{HPR}}\geq\Phi_e^k$. Therefore, $\Phi_e^{\mathrm{HPR}}=\Phi_e^k$, ensuring follower optimality at that price.

The cut in \eqref{eq:follower_optimality_cut} is a problem-specific specialization of the general optimality condition proposed by \cite{nie2017bilevel} for bilevel problems whose lower-level feasible region is independent of the upper-level decision. While their formulation expresses follower optimality generically by comparing the candidate follower solution against feasible lower-level alternatives, the particular structure of the EC objective allows this condition to be written explicitly in terms of the leader's flexibility-price variables. In particular, the coefficient $-\mathcal{F}^{*,k}_{e,t}S_b^e$ determines the sensitivity of the cut with respect to $\lambda^{fx}_{e,t}$, playing a role analogous to the dual-based sensitivity appearing in a classical Benders cut, but obtained here directly from the primal optimal EC response. Importantly, \eqref{eq:follower_optimality_cut} is valid for every bilevel-feasible solution because \eqref{eq_cut_hpr} holds for any admissible $\boldsymbol{\lambda}^{fx}_e$. Therefore, the cut does not remove any feasible solution of the original bilevel problem; it only eliminates HPR solutions that satisfy the follower constraints but not follower optimality.

\subsection{Scalable LBBD formulation}
Although the LBBD formulation preserves the complete bilevel structure, its computational burden can become significant for larger instances because each HPR iteration retains two particularly demanding components. First, the lower-level EC formulation includes the convex branch-flow relaxation, whose coupling between squared voltage and current magnitudes introduces second-order conic constraints that substantially increase HPR complexity when replicated across multiple ECs and time periods. Second, each follower-optimality cut in \eqref{eq:follower_optimality_cut} contains products between the flexibility-price variables and the corresponding flexibility quantities, so that every new cut introduces additional bilinear terms into the HPR. To improve scalability, we therefore adopt two complementary approximations. The first approximation (LBBD-I) replaces the convex branch-flow representation of the EC networks with a lossless linearized DistFlow model \cite{25627} and a linear approximation of the apparent-power limit \cite{7426863}, thereby removing the voltage--current conic coupling and reducing the computational burden of the HPR. Since congestion management is performed at the MV-DN level, the scalable formulation trades part of the internal EC-network accuracy for computational tractability. Neglecting EC losses may overestimate the flexibility available at the MV--EC interface; nevertheless, the linearized model still captures the network topology and line parameters through $R$ and $X$, as well as voltage and thermal operating limits, retaining the main network restrictions relevant to the EC flexibility response.The second approximation (LBBD-II) builds upon LBBD-I by additionally addressing the bilinear terms introduced by the follower-optimality cuts through a McCormick relaxation \cite{McCormick1976}, yielding a tractable linear representation over bounded price and flexibility domains.

In particular, the bilinear component of the EC objective embedded in the HPR is
\begin{equation}
-\sum_{t\in\mathcal{T}}\lambda^{fx}_{e,t}\left(\mathcal{F}^{-}_{e,t}+\mathcal{F}^{+}_{e,t}\right)S_b^e,
\label{eq_1}
\end{equation}

where both $\lambda^{fx}_{e,t}$ and $\mathcal{F}^{-}_{e,t},\mathcal{F}^{+}_{e,t}$ are continuous HPR decision variables. To obtain a linear representation, the auxiliary variables $W^{-}_{e,t}$ and $W^{+}_{e,t}$ are introduced as
\begin{subequations}
\label{eq_2}
\begin{align}
W^{-}_{e,t} &\simeq \lambda^{fx}_{e,t}\mathcal{F}^{-}_{e,t}S_b^e, \label{eq_2a}\\
W^{+}_{e,t} &\simeq \lambda^{fx}_{e,t}\mathcal{F}^{+}_{e,t}S_b^e. \label{eq_2b}
\end{align}
\end{subequations}

To tighten the standard McCormick relaxation, we divide the admissible domain of $\lambda^{fx}_{e,t}$ into $N^{seg}$ uniform intervals, following the univariate piecewise McCormick approach in \cite{CASTRO2015300}. A binary variable selects one active price interval for each EC and time period, and the corresponding price, flexibility, and product variables are represented over that interval. Within the active interval $s$, with local bounds $\underline{\lambda}^{fx}_{e,t,s}$ and $\overline{\lambda}^{fx}_{e,t,s}$, the following McCormick constraints are imposed for each flexibility direction:
\begin{subequations}
\label{eq_3}
\begin{align}
W^{\pm}_{e,t,s} &\geq \underline{\lambda}^{fx}_{e,t,s}\mathcal{F}^{\pm}_{e,t,s}S_b^e, \label{eq_3a}\\
W^{\pm}_{e,t,s} &\geq \overline{\lambda}^{fx}_{e,t,s}\mathcal{F}^{\pm}_{e,t,s}S_b^e+\overline{\mathcal{F}}^{\pm}_{e,t}S_b^e\lambda^{fx}_{e,t,s}-\overline{\lambda}^{fx}_{e,t,s}\overline{\mathcal{F}}^{\pm}_{e,t}S_b^e\delta_{e,t,s}, \label{eq_3b}\\
W^{\pm}_{e,t,s} &\leq \overline{\lambda}^{fx}_{e,t,s}\mathcal{F}^{\pm}_{e,t,s}S_b^e, \label{eq_3c}\\
W^{\pm}_{e,t,s} &\leq \underline{\lambda}^{fx}_{e,t,s}\mathcal{F}^{\pm}_{e,t,s}S_b^e+\overline{\mathcal{F}}^{\pm}_{e,t}S_b^e\lambda^{fx}_{e,t,s}-\underline{\lambda}^{fx}_{e,t,s}\overline{\mathcal{F}}^{\pm}_{e,t}S_b^e\delta_{e,t,s}. \label{eq_3d}
\end{align}
\end{subequations}

Thus, increasing $N^{seg}$ narrows the active price interval and tightens the representation of the price--flexibility product, while increasing the number of binary variables and linear constraints. For $N^{seg}=1$, the formulation reduces to the standard McCormick relaxation \cite{McCormick1976}. Using the resulting auxiliary variables, the EC objective embedded in the HPR is represented as
\begin{equation}
\widetilde{\Phi}_e^{\mathrm{HPR}}=F_e(\mathbf{y}_e)-\sum_{t\in\mathcal{T}}\left(W^{-}_{e,t}+W^{+}_{e,t}\right),
\label{eq_4}
\end{equation}

and the follower-optimality cut becomes
\begin{equation}
\widetilde{\Phi}_e^{\mathrm{HPR}}\leq\Phi_e^k-\sum_{t\in\mathcal{T}}\mathcal{F}^{*,k}_{e,t}S_b^e\left(\lambda^{fx}_{e,t}-\lambda^{fx,k}_{e,t}\right),\qquad \forall e\in\mathcal{E}.
\label{eq_5}
\end{equation}

Because the scalable formulation replaces the exact price--flexibility product with its piecewise McCormick representation, we assess convergence by comparing the exact and approximated EC objective values at the HPR solution. At iteration $k$, $\Phi_e^{\mathrm{HPR},k}$ denotes the EC objective evaluated using the exact product at the HPR solution, while $\widetilde{\Phi}_e^{\mathrm{HPR},k}$ denotes the value used internally by the piecewise-McCormick HPR. After fixing $\boldsymbol{\lambda}^{fx,k}_e$, the original EC problem is solved to optimality, yielding $\Phi_e^k$. The corresponding gaps are
\begin{subequations}
\label{eq_6}
\begin{align}
Gap^{true}_{e,k} &= \Phi_e^{\mathrm{HPR},k}-\Phi_e^k, \label{eq_6a}\\
Gap^{Mc}_{e,k} &= \widetilde{\Phi}_e^{\mathrm{HPR},k}-\Phi_e^k, \label{eq_6b}\\
\Delta^{Mc}_{e,k} &= \Phi_e^{\mathrm{HPR},k}-\widetilde{\Phi}_e^{\mathrm{HPR},k}. \label{eq_6c}
\end{align}
\end{subequations}

The implemented stopping criterion is based on the McCormick follower-optimality gap,
\begin{equation}
\left|Gap^{Mc}_{e,k}\right|\leq\epsilon^{opt},\qquad \forall e\in\mathcal{E}.
\label{eq_7}
\end{equation}

If $Gap^{Mc}_{e,k}>\epsilon^{opt}$, we generate a new follower-optimality cut in \eqref{eq_5} using the optimal response of the original EC problem. 

\section{Case Study and Computational Results}\label{Case_Study}

\subsection{Case study}
\begin{figure}[h]
    \centering
    \includegraphics[width=0.7\textwidth]{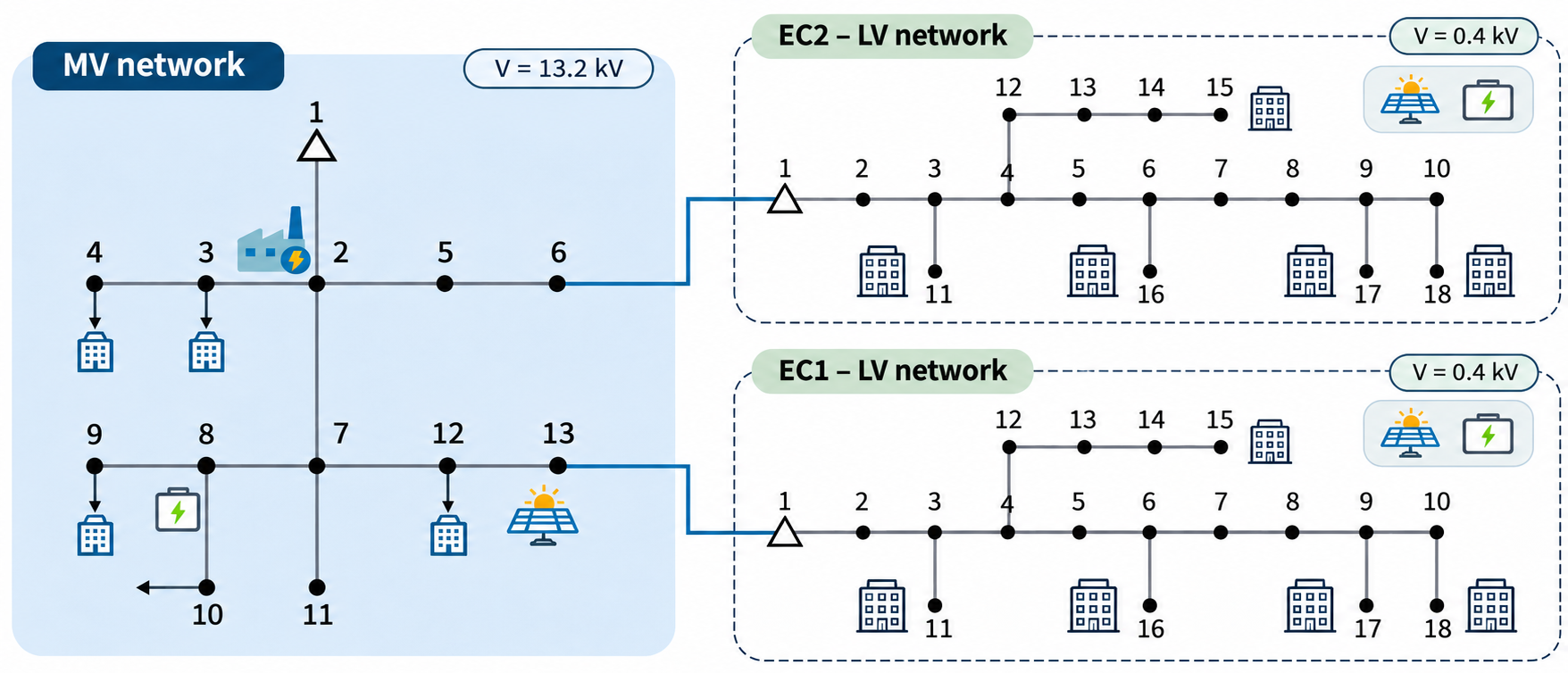}
    \caption{Representative configuration of Case I: IEEE 13-bus MV-DN connected to two CIGRE 18-bus LV-DNs.}
    \label{small_case}
\end{figure}

\begin{figure}[h]
    \centering
    \includegraphics[width=0.7\textwidth]{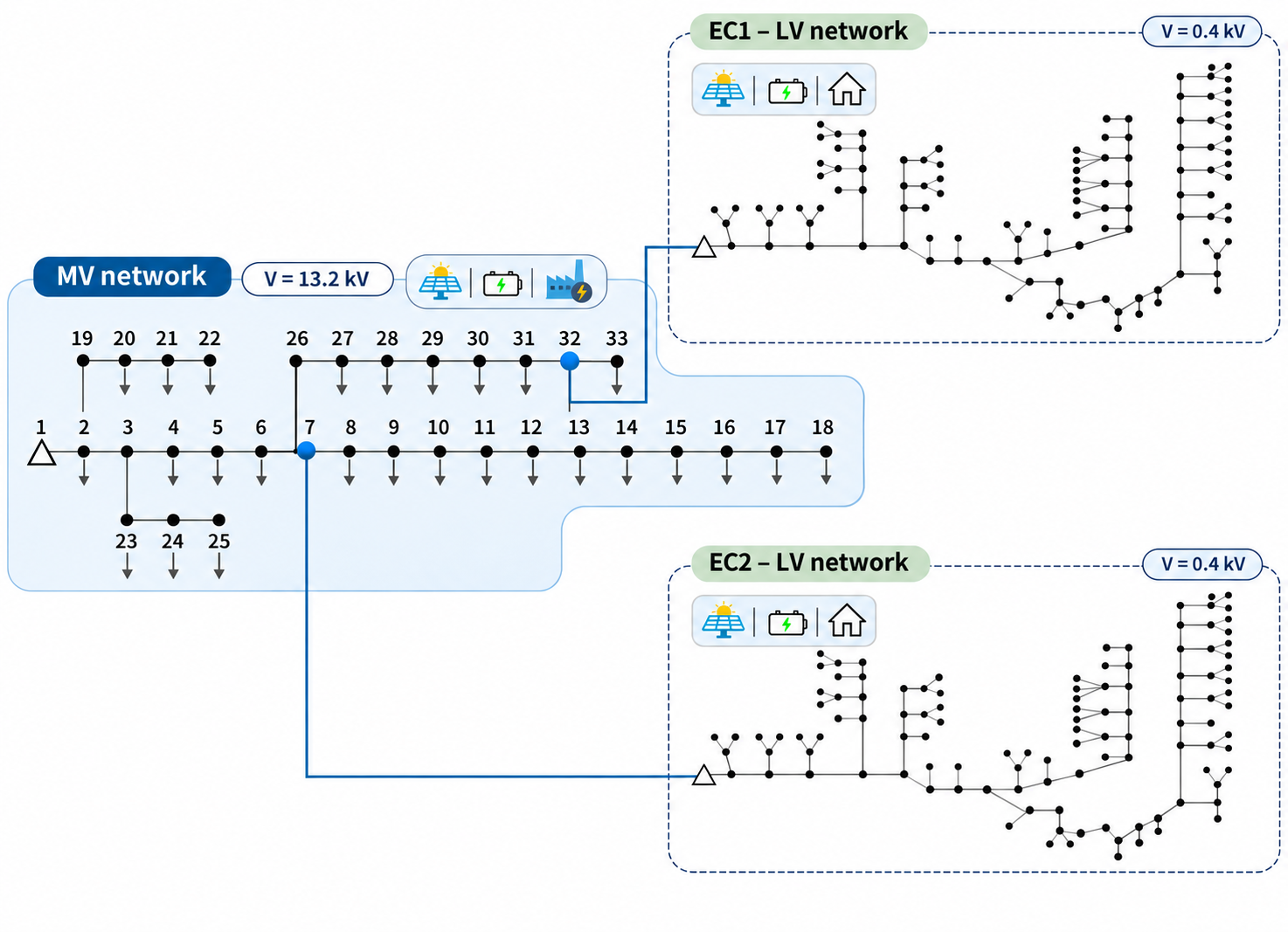}
    \caption{Representative configuration of Case II: IEEE 33-bus MV-DN with two reduced IEEE European 206-bus LV-DNs}
    \label{big_case}
\end{figure}

The proposed optimization models and solution algorithms are evaluated using two case studies with different network configurations and DER penetration levels. Case I considers an IEEE 13-bus MV-DN \cite{916993} connected to up to four ECs, each represented by a CIGRE 18-bus LV-DN \cite{manojkumar2020voltage} with residential building loads. The four ECs are connected to MV buses 4, 6, 7, and 13, respectively, with their demand and DER capacities scaled according to the peak demand at their corresponding MV connection buses. Case II extends the evaluation to an IEEE 33-bus MV-DN \cite{9258930} connected to two reduced IEEE European 206-bus LV-DNs \cite{9916806}, representing residential communities, at MV buses 32 and 7. Both configurations include PV generation, BESS, and flexible demand at the MV and LV levels, together with conventional dispatchable generation at the MV level. Figures~\ref{small_case} and~\ref{big_case} illustrate the corresponding network configurations. Both case studies consider a 24-hour scheduling horizon with a 1-hour time resolution.

To evaluate the computational performance and scalability of the proposed solution algorithms, we further extend Case I with a sensitivity analysis that varies the number and locations of connected ECs and the network congestion threshold. Specifically, we progressively increase the number of participating ECs from one to four, considering all possible combinations of the four connection buses. In addition, the congestion threshold $\rho^{cong}$ introduced in Section 4.2 is set to either 80\% or 85\% of the line thermal capacity. Stage 2 uses these thresholds to identify network operating conditions that require flexibility activation, generating different activation patterns to coordinate through the bilevel model in Stage 3. Combining the 15 possible EC configurations with the two congestion thresholds results in 30 scenarios, summarized in Table~\ref{tab_scenarios}.

\begin{table*}[h]
\centering
\caption{Case I: EC configurations and congestion thresholds for the 30 scenarios. Odd and even scenarios correspond to $\rho^{cong}=0.80$ and $0.85$, respectively.}
\label{tab_scenarios}
\small
\setlength{\tabcolsep}{8pt}
\renewcommand{\arraystretch}{1.05}

\begin{tabular}{lcccc@{\hspace{12pt}}lcccc}
\toprule
\textbf{Scenarios} & \textbf{EC1} & \textbf{EC2} & \textbf{EC3} & \textbf{EC4}
& \textbf{Scenarios} & \textbf{EC1} & \textbf{EC2} & \textbf{EC3} & \textbf{EC4} \\
\cmidrule(lr){1-5} \cmidrule(lr){6-10}

S01--S02 & 4  & -- & -- & --
& S15--S16 & 6 & 7 & -- & -- \\

S03--S04 & 6  & -- & -- & --
& S17--S18 & 6 & 13 & -- & -- \\

S05--S06 & 7  & -- & -- & --
& S19--S20 & 7 & 13 & -- & -- \\

S07--S08 & 13 & -- & -- & --
& S21--S22 & 4 & 6 & 7 & -- \\

S09--S10 & 4  & 6 & -- & --
& S23--S24 & 4 & 6 & 13 & -- \\

S11--S12 & 4  & 7 & -- & --
& S25--S26 & 4 & 7 & 13 & -- \\

S13--S14 & 4  & 13 & -- & --
& S27--S28 & 6 & 7 & 13 & -- \\

& & & & &
S29--S30 & 4 & 6 & 7 & 13 \\

\bottomrule
\end{tabular}
\end{table*}

The sensitivity analysis focuses on these two dimensions to assess the proposed algorithms' computational behavior under increasing coordination complexity and different network congestion conditions. Increasing the number of connected ECs expands the number of follower problems and their associated coordination decisions. Meanwhile, because network congestion is essential for triggering flexibility requirements and evaluating the subsequent coordination process, varying the congestion threshold provides a controlled way to generate different activation patterns in Stage 2. This approach facilitates systematic evaluation of the algorithms across different EC configurations, as modifying demand or PV generation profiles would make it harder to ensure sufficiently consistent congestion conditions for comparisons. Accordingly, demand and PV generation profiles are kept unchanged across scenarios, allowing the analysis to focus on the effects of EC participation and flexibility activation requirements.

Table~\ref{tab_case_studies} summarizes the network characteristics, number of consumers, installed DER capacities, and penetration levels for each MV-DN, EC, and complete system. We calculate PV and BESS penetration levels as the installed PV capacity and rated BESS power, respectively, relative to the corresponding aggregate demand. The complete input datasets, optimization models, and solution algorithms used in both case studies are available in \cite{GarciaMunoz2026LBBD}, including detailed network specifications, technical parameters, and operational and market data required to ensure reproducibility. We implemented all computational experiments in Python using Pyomo for mathematical modeling and Gurobi as the optimization solver, and ran them on a workstation equipped with an Intel Core i9-14900HX processor (2.20 GHz) and 64 GB of RAM. The optimality tolerance $\epsilon^{\mathrm{opt}}$ is set to $10^{-3}$ for LBBD and LBBD-I and $10^{-4}$ for LBBD-II, while the relative MIP gap in Gurobi is set to $10^{-4}$ for all formulations.

\begin{table*}[h]
\centering
\caption{Network and DER characteristics of the two case studies.}
\label{tab_case_studies}
\small
\setlength{\tabcolsep}{3.5pt}
\renewcommand{\arraystretch}{1.1}
\begin{tabular}{lcccccccccc}
\toprule
\multirow{2}{*}{\textbf{Parameter}}
& \multicolumn{6}{c}{\textbf{Case I}}
& \multicolumn{4}{c}{\textbf{Case II}} \\
\cmidrule(lr){2-7} \cmidrule(lr){8-11}
& MV & EC1 & EC2 & EC3 & EC4 & \textbf{Total}
& MV & EC1 & EC2 & \textbf{Total} \\
\midrule

No. of buses
& 13 & 18 & 18 & 18 & 18 & 85
& 33 & 116 & 116 & 265 \\

No. of lines
& 12 & 17 & 17 & 17 & 17 & 80
& 32 & 115 & 115 & 262 \\

No. of consumers
& 9 & 5 & 5 & 5 & 5 & 29
& 32 & 55 & 55 & 142 \\

\midrule

No. of PV units
& 1 & 3 & 3 & 3 & 3 & 13
& 2 & 22 & 34 & 58 \\

No. of BESS units
& 1 & 2 & 2 & 2 & 2 & 9
& 2 & 10 & 16 & 28 \\

PV penetration (\%)
& 37.35 & 69.43 & 69.43 & 77.14 & 77.14 & 49.95
& 73.42 & 39.55 & 81.63 & 72.33 \\

BESS penetration (\%)
& 14.01 & 19.54 & 21.99 & 24.43 & 22.86 & 16.97
& 24.47 & 13.64 & 15.31 & 23.37 \\

Nominal demand (MW)
& 1.071 & 0.079 & 0.126 & 0.175 & 0.175 & 1.626
& 4.086 & 0.220 & 0.294 & 4.600 \\

PV capacity (MW)
& 0.400 & 0.055 & 0.087 & 0.135 & 0.135 & 0.812
& 3.000 & 0.087 & 0.240 & 3.327 \\

BESS power (MW)
& 0.150 & 0.015 & 0.028 & 0.043 & 0.040 & 0.276
& 1.000 & 0.030 & 0.045 & 1.075 \\

BESS energy (MWh)
& 0.300 & 0.031 & 0.055 & 0.086 & 0.080 & 0.552
& 3.000 & 0.070 & 0.105 & 3.175 \\

Conv. generation (MW)
& 0.2 & -- & -- & -- & -- & 0.2
& 4.0 & -- & -- & 4.0 \\

\bottomrule
\end{tabular}
\end{table*}
















\subsection{Price–Flexibility Trade-off}\label{trade_off_sub}

We first analyze the economic interpretation of the iterative solution process, examining how the initial coordination decisions evolve toward a price–flexibility equilibrium that aligns the conflicting objectives of the MV operator and the ECs. In this regard, Table~\ref{tab_iterative_performance_S29} shows the convergence of the proposed LBBD algorithm for scenario S29, which considers four ECs connected to the MV network and a line-loading threshold of 80\% to identify congestion-related flexibility requirements. In this scenario, flexibility is requested only from EC2 and EC4, while EC1 and EC3's objective values remain unchanged throughout the iterations. The results illustrate the trade-off between the MV operator's objective and the ECs' optimal responses as flexibility remuneration prices are adjusted. In the first iteration, the HPR achieves its lowest objective value by selecting the minimum admissible remuneration prices, while the participating ECs exhibit their highest operating costs. As subsequent iterations restore the ECs' optimality conditions, remuneration prices adjust to reflect the individual costs of shifting demand within each community. Consequently, the HPR objective increases, while the EC objective values initially decrease and then adjust until convergence. The convergence gaps decrease substantially within the first few iterations, with EC2 already reaching approximately $4.5\times10^{-4}$ by the third iteration, while EC4 continues to converge until the sixth iteration. Finally, the computational times show that the HPR accounts for nearly the entire solution time, with the follower problems requiring comparatively negligible effort.

\begin{table}[h]
\centering
\caption{Convergence and computational performance by iteration (S29).}
\label{tab_iterative_performance_S29}
\small
\resizebox{\textwidth}{!}{
\begin{tabular}{c ccccc cc cc}
\toprule
& \multicolumn{5}{c}{Objective values}
& \multicolumn{2}{c}{Exact gap}
& \multicolumn{2}{c}{Computational time [s]} \\
\cmidrule(lr){2-6}
\cmidrule(lr){7-8}
\cmidrule(lr){9-10}

Iteration
& $F^{\mathrm{HPR}}$
& $\Phi_{\mathrm{EC1}}^{\mathrm{F}}$
& $\Phi_{\mathrm{EC2}}^{\mathrm{F}}$
& $\Phi_{\mathrm{EC3}}^{\mathrm{F}}$
& $\Phi_{\mathrm{EC4}}^{\mathrm{F}}$
& EC2
& EC4
& $t^{\mathrm{HPR}}$
& $t^{\mathrm{Total}}$
\\
\midrule

1 & 203.84 & 47.38 & 75.61 & 102.47 & 102.07
& $6.52$ & $8.40\times10^{1}$
& 1.01 & 1.55 \\

2 & 204.18 & 47.38 & 75.23 & 102.47 & 101.22
& $5.28\times10^{-2}$ & $1.14\times10^{-1}$
& 2.29 & 2.66 \\

3 & 204.53 & 47.38 & 75.56 & 102.47 & 101.54
& $4.54\times10^{-4}$ & $7.27\times10^{-2}$
& 67.82 & 68.20 \\

4 & 204.55 & 47.38 & 75.56 & 102.47 & 101.58
& $4.54\times10^{-4}$ & $2.84\times10^{-2}$
& 64.55 & 64.93 \\

5 & 204.63 & 47.38 & 75.56 & 102.47 & 101.80
& $4.55\times10^{-4}$ & $1.39\times10^{-3}$
& 81.09 & 81.52 \\

6 & 204.64 & 47.38 & 75.56 & 102.47 & 101.79
& $4.54\times10^{-4}$ & $6.30\times10^{-4}$
& 176.34 & 176.70 \\

\bottomrule
\end{tabular}
}
\end{table}

\subsection{Computational performance} \label{Comp_performance}
Table~\ref{tab_case_I_performance} summarizes the computational performance of the three LBBD formulations across the 30 scenarios of Case I, including the number of flexibility activations, objective function deviations, convergence iterations, and execution times. Overall, both scalable formulations (I-II) substantially reduce computational time compared with the original LBBD, particularly LBBD-II, which solves all scenarios in under four seconds and requires few iterations. These improvements are achieved with relatively small deviations in the HPR objective function, remaining below 3\% in 29 of the 30 scenarios. Moreover, LBBD-I generally yields objective values closer to the original formulation, although the additional McCormick relaxation in LBBD-II introduces only marginal differences in most cases.

\begin{table*}[ht]
\centering
\caption{Case I: Flexibility activations and computational performance
of the three LBBD formulations across the 30 scenarios.}
\label{tab_case_I_performance}
\scriptsize
\setlength{\tabcolsep}{3.5pt}
\renewcommand{\arraystretch}{1.05}
\resizebox{\textwidth}{!}{
\begin{tabular}{lccccccccccccc}
\toprule
\multirow{2}{*}{\textbf{Scenario}}
& \multicolumn{4}{c}{\textbf{Flexibility activations}}
& \multicolumn{3}{c}{\textbf{Objective values}}
& \multicolumn{3}{c}{\textbf{CPU time (s)}}
& \multicolumn{3}{c}{\textbf{Iterations}} \\
\cmidrule(lr){2-5}
\cmidrule(lr){6-8}
\cmidrule(lr){9-11}
\cmidrule(lr){12-14}
& EC1 & EC2 & EC3 & EC4
& $F^{HPR}$ & I (\%) & II (\%)
& LBBD & I & II
& LBBD & I & II \\
\midrule
S01 & 4 & -- & -- & -- & 298.5 & 0.06 & 0.06 & 12.1 & 3.0 & 1.3 & 6 & 7 & 7 \\
S02 & 0 & -- & -- & -- & 299.7 & 0.06 & 0.06 & 0.9 & 0.3 & 0.3 & 2 & 2 & 2 \\
S03 & 2 & -- & -- & -- & 129.5 & 0.37 & 0.39 & 44.8 & 0.7 & 0.6 & 2 & 2 & 2 \\
S04 & 0 & -- & -- & -- & 129.7 & 0.38 & 0.38 & 30.9 & 0.6 & 0.5 & 2 & 2 & 2 \\
S05 & 0 & -- & -- & -- & 64.6 & 1.14 & 1.14 & 138.4 & 0.5 & 0.6 & 2 & 2 & 2 \\
S06 & 0 & -- & -- & -- & 64.6 & 1.14 & 1.14 & 125.9 & 0.6 & 0.6 & 2 & 2 & 2 \\
S07 & 3 & -- & -- & -- & 142.2 & 0.60 & 0.68 & 26.5 & 2.2 & 0.9 & 3 & 3 & 3 \\
S08 & 3 & -- & -- & -- & 142.2 & 0.60 & 0.68 & 27.2 & 2.5 & 1.4 & 3 & 3 & 3 \\
S09 & 0 & 3 & -- & -- & 289.9 & 0.24 & 0.25 & 31.6 & 2.2 & 0.8 & 3 & 3 & 3 \\
S10 & 0 & 2 & -- & -- & 290.2 & 0.25 & 0.25 & 6.4 & 0.7 & 0.7 & 3 & 3 & 3 \\
S11 & 0 & 2 & -- & -- & 211.4 & 0.54 & 0.53 & 8.8 & 0.8 & 0.4 & 3 & 3 & 2 \\
S12 & 0 & 2 & -- & -- & 211.4 & 0.54 & 0.53 & 8.4 & 0.8 & 0.5 & 3 & 3 & 2 \\
S13 & 0 & 5 & -- & -- & 301.6 & 0.33 & 0.42 & 1084.7 & 13.5 & 2.2 & 12 & 6 & 6 \\
S14 & 0 & 4 & -- & -- & 302.4 & 0.36 & 0.40 & 151.7 & 7.4 & 0.8 & 6 & 5 & 3 \\
S15 & 2 & 0 & -- & -- & 62.1 & 6.13 & 6.13 & 8184.8 & 1.1 & 1.2 & 2 & 2 & 2 \\
S16 & 0 & 0 & -- & -- & 59.4 & 1.85 & 1.85 & 150.8 & 0.9 & 0.9 & 2 & 2 & 2 \\
S17 & 3 & 3 & -- & -- & 133.2 & 0.99 & 1.10 & 66.8 & 3.3 & 1.3 & 3 & 3 & 3 \\
S18 & 0 & 3 & -- & -- & 133.4 & 1.00 & 1.08 & 33.3 & 3.3 & 1.0 & 3 & 3 & 3 \\
S19 & 0 & 3 & -- & -- & 69.5 & 2.00 & 2.16 & 161.8 & 3.8 & 1.5 & 3 & 3 & 3 \\
S20 & 0 & 3 & -- & -- & 69.5 & 2.00 & 2.16 & 175.3 & 5.3 & 1.7 & 3 & 3 & 3 \\
S21 & 2 & 3 & 2 & -- & 201.3 & 0.80 & 0.81 & 180.3 & 2.6 & 1.0 & 3 & 3 & 3 \\
S22 & 2 & 2 & 2 & -- & 201.5 & 0.81 & 0.80 & 15.0 & 1.4 & 1.0 & 3 & 4 & 2 \\
S23 & 0 & 3 & 5 & -- & 291.8 & 0.50 & 0.60 & 4160.3 & 33.5 & 3.6 & 11 & 8 & 6 \\
S24 & 0 & 2 & 4 & -- & 292.9 & 0.56 & 0.61 & 402.4 & 10.9 & 1.5 & 6 & 5 & 4 \\
S25 & 0 & 2 & 4 & -- & 213.9 & 0.93 & 0.99 & 311.0 & 12.0 & 2.1 & 6 & 5 & 4 \\
S26 & 2 & 2 & 4 & -- & 213.7 & 0.93 & 0.98 & 356.7 & 10.0 & 3.1 & 6 & 5 & 5 \\
S27 & 2 & 0 & 3 & -- & 63.7 & 2.72 & 2.94 & 3136.0 & 3.4 & 1.7 & 3 & 3 & 3 \\
S28 & 0 & 0 & 3 & -- & 63.9 & 2.74 & 2.91 & 220.7 & 3.2 & 1.6 & 3 & 3 & 3 \\
S29 & 0 & 3 & 0 & 4 & 204.6 & 1.21 & 1.28 & 395.6 & 11.6 & 2.6 & 6 & 5 & 5 \\
S30 & 0 & 0 & 2 & 4 & 204.7 & 1.22 & 1.27 & 325.1 & 10.5 & 1.9 & 6 & 5 & 5 \\
\bottomrule
\end{tabular}
}
\end{table*}

A closer examination suggests that these deviations tend to increase with the number of connected ECs, although their magnitude also depends on the specific network configuration. In particular, scenarios involving an EC connected at MV bus 7 generally exhibit larger deviations and, in several cases, substantially higher computational times for the original LBBD, especially when combined with ECs connected at buses 6 or 13. This behavior is not directly explained by the number of flexibility activations, suggesting that the location of the connected ECs and the resulting network configuration may influence both computational difficulty and approximation accuracy, even when some communities do not actively provide flexibility. For example, S23 involves eight flexibility activations and requires more than 4000 seconds with the original formulation, yet the deviations of LBBD-I and LBBD-II remain at only 0.50\% and 0.60\%, respectively. This contrasts with configurations involving bus 7, where larger deviations can occur despite fewer flexibility activations.

The most notable case is S15, which exhibits the largest objective deviations (6.13\% for both scalable formulations) and the highest computational time for the original LBBD. In this regard, S15 is the only scenario in which flexibility is requested in Stage 2, but no EC flexibility is delivered in Stage 3, indicating that the offered prices do not provide sufficient economic incentives for the ECs to modify their operation. Nevertheless, the lossless approximation changes the MV network's operating strategy: while the original LBBD does not activate conventional demand flexibility, both scalable formulations (I-II) employ demand shifting, resulting in different dispatch decisions and operating costs. This suggests that, under particular operating conditions, neglecting LV network losses can alter the optimal coordination and dispatch strategy, leading to objective deviations greater than those generally observed. 

To further examine these objective-function differences, Table~\ref{tab_case_I_flexibility} compares the flexibility delivered by each EC under the original LBBD formulation with the corresponding percentage deviations obtained using the two scalable alternatives. For LBBD-I, the differences are negligible in most scenarios, indicating that neglecting LV network losses has a limited impact on the resulting flexibility response. When differences arise, they generally correspond to slightly higher flexibility provision, consistent with the additional operational margin introduced by the lossless network approximation. However, S13 and S23 show different behavior, with flexibility provision decreasing by 4.04\% and 5.97\%, respectively. Both scenarios involve an EC connected at MV bus 13 with five flexibility activation periods. To assess whether these differences relate to the accuracy of the original SOCP relaxation, we evaluated its conic gap, which showed relatively small deviations from the original DistFlow equality at the EC level. This suggests that the flexibility differences are not primarily explained by an inaccurate conic relaxation, but may instead reflect changes in the optimal coordination strategy arising from the simplified network representation and the corresponding operating conditions.

\begin{table*}[ht]
\centering
\caption{Case I: Flexibility delivered by the ECs and relative deviations
of the scalable formulations with respect to LBBD. Positive and negative
deviations indicate increases and decreases in flexibility provision, respectively.}
\label{tab_case_I_flexibility}
\scriptsize
\setlength{\tabcolsep}{3.5pt}
\renewcommand{\arraystretch}{1.05}
\resizebox{\textwidth}{!}{
\begin{tabular}{lcccccccccccc}
\toprule
\multirow{2}{*}{\textbf{Scenario}}
& \multicolumn{4}{c}{\textbf{LBBD (kWh)}}
& \multicolumn{4}{c}{\textbf{LBBD-I (\%)}}
& \multicolumn{4}{c}{\textbf{LBBD-II (\%)}} \\
\cmidrule(lr){2-5}
\cmidrule(lr){6-9}
\cmidrule(lr){10-13}
& EC1 & EC2 & EC3 & EC4
& EC1 & EC2 & EC3 & EC4
& EC1 & EC2 & EC3 & EC4 \\
\midrule
S01 & 44.0 & -- & -- & -- & 0 & -- & -- & -- & 0 & -- & -- & -- \\
S02 & 0    & -- & -- & -- & 0 & -- & -- & -- & 0 & -- & -- & -- \\
S03 & 11.6 & -- & -- & -- & 0 & -- & -- & -- & 18.21 & -- & -- & -- \\
S04 & 0    & -- & -- & -- & 0 & -- & -- & -- & 0 & -- & -- & -- \\
S05 & 0    & -- & -- & -- & 0 & -- & -- & -- & 0 & -- & -- & -- \\
S06 & 0    & -- & -- & -- & 0 & -- & -- & -- & 0 & -- & -- & -- \\
S07 & 46.4 & -- & -- & -- & 0 & -- & -- & -- & 15.74 & -- & -- & -- \\
S08 & 46.4 & -- & -- & -- & 0 & -- & -- & -- & 15.74 & -- & -- & -- \\
S09 & 0    & 25.2 & -- & -- & 0 & 0.02 & -- & -- & 0 & 8.49 & -- & -- \\
S10 & 0    & 13.6 & -- & -- & 0 & 0.04 & -- & -- & 0 & 0.04 & -- & -- \\
S11 & 0    & 18.9 & -- & -- & 0 & 0 & -- & -- & 0 & 0 & -- & -- \\
S12 & 0    & 18.9 & -- & -- & 0 & 0 & -- & -- & 0 & 0 & -- & -- \\
S13 & 0    & 96.8 & -- & -- & 0 & -4.04 & -- & -- & 0 & 10.47 & -- & -- \\
S14 & 0    & 65.3 & -- & -- & 0 & 0.06 & -- & -- & 0 & 11.25 & -- & -- \\
S15 & 0    & 0    & -- & -- & 0 & 0 & -- & -- & 0 & 0 & -- & -- \\
S16 & 0    & 0    & -- & -- & 0 & 0 & -- & -- & 0 & 0 & -- & -- \\
S17 & 11.6 & 46.3 & -- & -- & 0 & 0.20 & -- & -- & 18.40 & 15.80 & -- & -- \\
S18 & 0    & 46.4 & -- & -- & 0 & 0 & -- & -- & 0 & 15.73 & -- & -- \\
S19 & 0    & 46.3 & -- & -- & 0 & 0.04 & -- & -- & 0 & 15.62 & -- & -- \\
S20 & 0    & 46.3 & -- & -- & 0 & 0.04 & -- & -- & 0 & 15.62 & -- & -- \\
S21 & 8.5  & 25.2 & 18.9 & -- & 0 & 0 & 0 & -- & 0 & 8.50 & 0 & -- \\
S22 & 8.5  & 13.6 & 18.9 & -- & 0.01 & 0.05 & 0 & -- & 0.01 & 0.05 & 0 & -- \\
S23 & 0    & 25.2 & 98.8 & -- & 0 & 0 & -5.97 & -- & 0 & 8.49 & 8.14 & -- \\
S24 & 0    & 13.6 & 65.3 & -- & 0 & 0.03 & 0 & -- & 0 & 0.03 & 11.19 & -- \\
S25 & 0    & 18.9 & 65.3 & -- & 0 & 0 & 0 & -- & 0 & 0 & 11.05 & -- \\
S26 & 8.5  & 18.9 & 65.3 & -- & 0 & 0 & 0 & -- & 0 & 0 & 11.05 & -- \\
S27 & 11.6 & 0    & 46.4 & -- & 0 & 0 & 0 & -- & 18.40 & 0 & 15.57 & -- \\
S28 & 0    & 0    & 46.4 & -- & 0 & 0 & 0 & -- & 0 & 0 & 15.75 & -- \\
S29 & 0    & 25.2 & 0    & 65.3 & 0 & 0.08 & 0 & 0 & 0 & 8.58 & 0 & 11.06 \\
S30 & 0    & 0    & 18.9 & 65.3 & 0 & 0 & 0.23 & 0 & 0 & 0 & 0.23 & 11.19 \\
\bottomrule
\end{tabular}
}
\end{table*}

In contrast, LBBD-II exhibits more pronounced differences in flexibility provision, reaching approximately 18\% in some scenarios. This behavior can be explained by the piecewise McCormick relaxation, which replaces the exact bilinear price--flexibility products with auxiliary variables bounded by convex envelopes. Consequently, the remuneration represented in the HPR may differ from the actual product of the selected prices and flexibility quantities, modifying the economic trade-off that determines the coordinated response. This approximation can favor solutions with higher flexibility provision without a proportional increase in the represented remuneration cost, consistent with the predominantly higher flexibility quantities observed in LBBD-II. Nevertheless, these differences do not translate into comparable deviations in the overall objective function, which remains close to the original LBBD solution in most scenarios.

Although objective-function deviations provide an important measure of the impact of the simplifications introduced in LBBD-I and LBBD-II, these results should be interpreted with caution. Across the 30 scenarios, the flexibility delivered by the ECs represents, on average, less than 3\% of the MV--EC system's total energy demand. Consequently, differences in flexibility provision may have a relatively limited impact on the overall objective value, meaning that similar objective values may conceal differences in flexibility remuneration prices and the corresponding flexibility delivered by the ECs.

\subsection{Price–Flexibility Analysis}
\begin{figure}[h]
    \centering
    \includegraphics[width=1.0\textwidth]{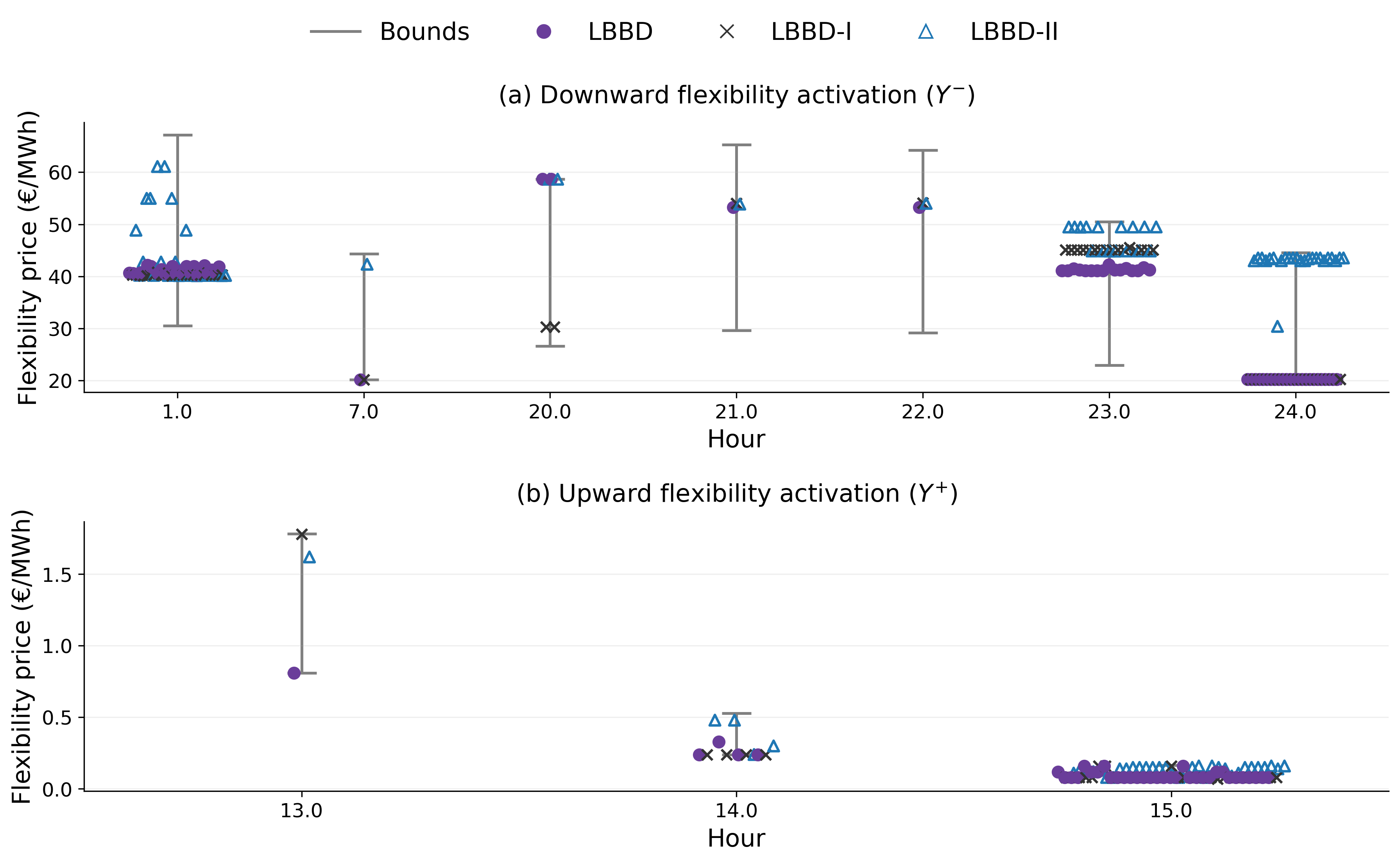}
    \caption{Price signal and flexibility response}
    \label{fig_EC1_price_flexibility}
\end{figure}

Figure~\ref{fig_EC1_price_flexibility} compares the flexibility remuneration prices obtained with the three LBBD formulations across the 30 scenarios of Case I, distinguishing between downward ($Y^-$) and upward ($Y^+$) flexibility activations. The vertical bars indicate the admissible price intervals, introduced to limit the computational burden of the bilevel formulation. Given the limited development of local flexibility markets at the distribution level, we define the admissible price interval as 50\%–110\% of the surplus energy compensation price established under the Spanish regulatory framework for self-consumption. Although flexibility remuneration does not necessarily follow the temporal profile of surplus energy prices, this approach provides a conservative price benchmark while allowing the model to explore the sensitivity of flexibility provision to different remuneration levels. Consequently, prices above the lower bound reflect the additional incentive required to obtain the corresponding flexibility.

Regarding the activation patterns, downward flexibility is mainly concentrated at hours 1, 23, and 24, whereas upward flexibility occurs predominantly at hour 15, with fewer activations at hours 13 and 14. Thus, for downward flexibility, the original LBBD formulation exhibits a consistent temporal pricing pattern across scenarios. During the evening activation periods, remuneration initially approaches the upper price bound and progressively decreases toward the lower bound in the final periods. This behavior suggests that stronger economic incentives are needed to induce flexibility in the early evening, while lower remuneration suffices toward the end of the scheduling horizon. However, prices increase again at hour 1, approaching the upper bound in several scenarios. Another notable observation is that, despite the freedom to select prices within the admissible intervals, solutions tend to cluster around similar values rather than spread across these ranges. Since demand and generation profiles remain unchanged across scenarios, this concentration may reflect similar remuneration thresholds at which the ECs modify their optimal operation, despite differences in network configurations and flexibility activation requirements.

Comparing the three formulations, LBBD-I generally produces remuneration prices close to the original formulation, with some differences at hours 20 and 23. In contrast, LBBD-II tends to select higher remuneration prices, particularly during the final downward-flexibility periods and in some scenarios at hour 1. This behavior is consistent with the piecewise McCormick relaxation, which allows the remuneration represented in the HPR to differ from the exact price--flexibility product, thereby modifying the economic trade-off between flexibility procurement and network operation. These higher prices are also consistent with the greater flexibility provision observed for LBBD-II in Table~\ref{tab_case_I_flexibility}, where several scenarios exhibit differences exceeding 10\% relative to the original formulation. 

To examine how these price differences affect flexibility provision, Table~\ref{tab_hourly_flexibility} summarizes the downward flexibility delivered by the three formulations, aggregated by hour across the 30 scenarios, together with the corresponding percentage deviations relative to the original LBBD. Consistent with the pricing results, LBBD-I remains closer to the original formulation, with a total flexibility deviation of only $-0.71\%$, compared with $10.10\%$ for LBBD-II. Although LBBD-I exhibits a relatively large deviation of $-18.36\%$ at hour 20, this difference is associated with only two scenarios. In contrast, LBBD-II shows a substantial increase of $36.84\%$ at hour 24, where flexibility is activated in 23 scenarios. This systematic difference is consistent with the remuneration prices observed in Fig.~\ref{fig_EC1_price_flexibility}: while LBBD and LBBD-I generally select prices near the lower admissible bound at this hour, LBBD-II tends to select prices near the upper bound, inducing greater flexibility provision.

\begin{table}[ht]
\centering
\caption{Hourly downward flexibility delivered by the three LBBD
formulations and deviations relative to LBBD across the 30 scenarios.}
\label{tab_hourly_flexibility}
\small
\setlength{\tabcolsep}{5pt}
\renewcommand{\arraystretch}{1.15}
\begin{tabular}{ccccccc}
\toprule
\multirow{2}{*}{\textbf{Hour}} &
\multirow{2}{*}{\textbf{N}} &
\multicolumn{3}{c}{\textbf{Downward flexibility (kWh)}} &
\multicolumn{2}{c}{\textbf{Deviation (\%)}} \\
\cmidrule(lr){3-5}
\cmidrule(lr){6-7}
& & \textbf{LBBD} & \textbf{LBBD-I} & \textbf{LBBD-II}
& \textbf{I} & \textbf{II} \\
\midrule
1  & 26 & 205.84 & 206.92 & 206.92 & 0.52   & 0.52 \\
20 & 2  & 33.82  & 27.61  & 35.85  & -18.36 & 5.99 \\
21 & 1  & 8.69   & 8.69   & 8.69   & 0.00   & 0.00 \\
22 & 1  & 9.05   & 9.05   & 9.05   & 0.00   & 0.00 \\
23 & 16 & 242.19 & 242.55 & 244.40 & 0.15   & 0.91 \\
24 & 23 & 168.78 & 168.78 & 230.95 & 0.00   & 36.84 \\
\midrule
\textbf{Total} & -- &
\textbf{668.38} & \textbf{663.60} & \textbf{735.86} &
\textbf{-0.71} & \textbf{10.10} \\
\bottomrule
\end{tabular}
\end{table}

Overall, these results highlight the trade-off between computational efficiency and the preservation of the price--flexibility relationship. By neglecting LV network losses, LBBD-I substantially reduces computational time while maintaining relatively small objective-function deviations and preserving flexibility remuneration and delivery patterns close to those of the original formulation. However, its computational performance remains sensitive to the number of iterations, since the optimality cuts retain bilinear price--flexibility terms, increasing the computational burden as additional cuts are introduced. In contrast, LBBD-II further reduces computational time by relaxing these bilinear terms, avoiding this source of complexity. Nevertheless, although its objective-function deviations remain relatively small, the McCormick relaxation can alter the relationship between remuneration prices and the resulting flexibility response, leading to significant differences in flexibility provision during certain periods.

\subsection{Comparison with Alternative Coordination Methods} \label{Comparison_methods}
To assess the economic outcomes of the proposed coordination framework, we compare LBBD with three alternative approaches that represent different mechanisms for determining flexibility remuneration and coordinating the MV network with the ECs. These alternatives follow the underlying principles of the coordination methods discussed in Section \ref{sec:literature}, while retaining the network models, resource constraints, and operating conditions considered in this study.

The first alternative adopts an ADMM-based coordination scheme, in which the MV operator and ECs solve their respective optimization problems independently and iteratively adjust their flexibility decisions. The coordination prices are updated according to the mismatch between the flexibility requested by the MV network and that offered by the ECs, seeking agreement on the exchanged quantities. The second alternative adopts a DLMP-based pricing mechanism, deriving flexibility remuneration signals from the dual variables of the MV nodal power-balance constraints. These marginal values are normalized within the admissible remuneration interval and communicated to the ECs, which optimize their responses before the MV operator determines its final dispatch. Unlike the bilevel formulation, neither approach explicitly allows the MV operator to select remuneration prices while anticipating the corresponding optimal EC response. The third alternative adopts a bid-based mechanism in which each EC constructs four hourly price profiles within the admissible remuneration bounds. The two intermediate price levels are obtained by clustering community members' individual flexibility costs, while the remaining levels correspond to the lower and upper price bounds. Each EC then optimizes its operation under these price profiles, generating four alternative price–flexibility offers. The MV operator selects the offer that minimizes its operating cost while satisfying network constraints. Thus, the ECs determine the available price–quantity combinations, while the MV operator decides which offer to accept.

\begin{figure}[h]
    \centering
    \includegraphics[width=1.0\textwidth]{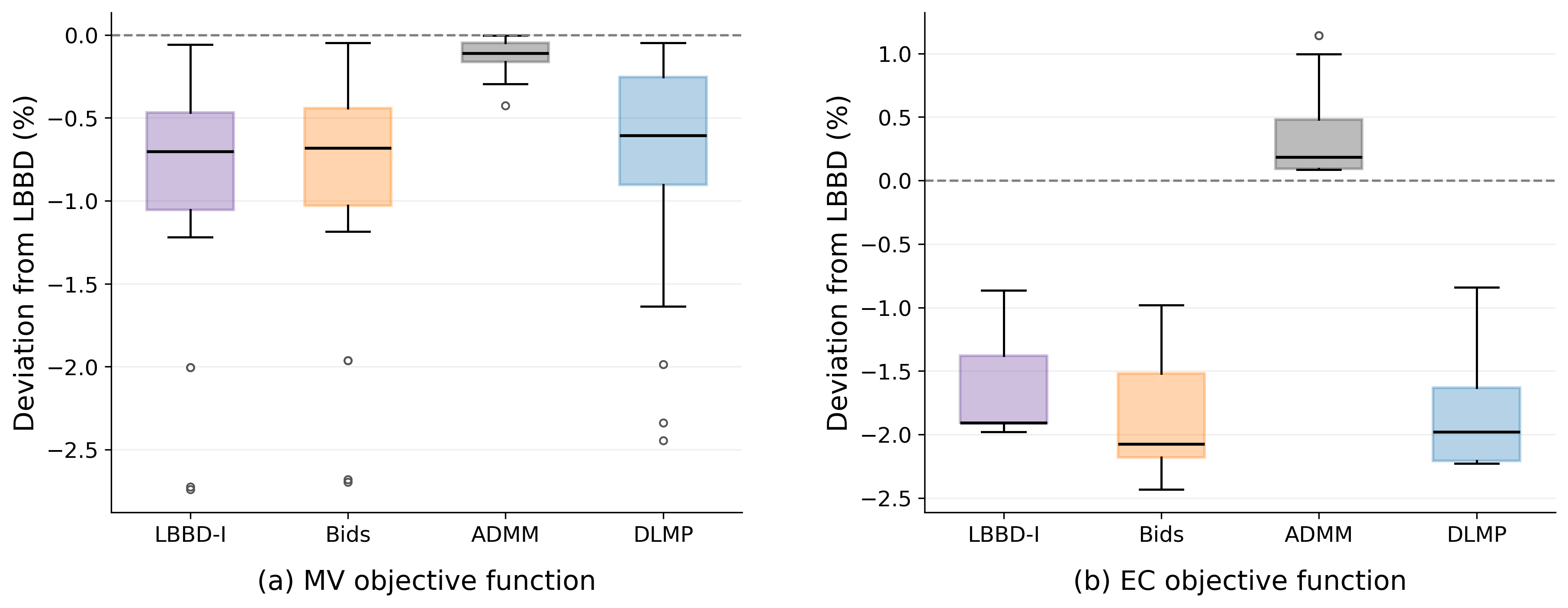}
    \caption{Objective function deviations relative to LBBD for (a) the MV network and (b) the ECs.}
    \label{FO_Deviations_from_LBBD}
\end{figure}

Building on the results discussed in Sections \ref{trade_off_sub} and \ref{Comp_performance}, we compare the original LBBD formulation and its scalable alternative (LBBD-I) with the three coordination mechanisms described above. Figure~\ref{FO_Deviations_from_LBBD} presents the deviations in the MV and EC objective functions relative to LBBD. Among the alternative mechanisms, ADMM achieves objective values closest to the original formulation for both the MV network and the ECs, outperforming LBBD-I in this respect. In contrast, LBBD-I, Bid-based, and DLMP-based exhibit similar deviations, although with different distributions. These results should, however, be interpreted with caution, since the alternative coordination mechanisms do not explicitly represent the interdependence between flexibility remuneration and optimal EC responses as the bilevel formulation does. Consequently, lower objective values do not necessarily imply an improvement over the bilevel solution. Moreover, as discussed in Section \ref{Comp_performance}, flexibility provision represents a relatively small share of the overall system operation, limiting its influence on the objective functions. Therefore, the following analysis focuses on how well the alternative coordination mechanisms reproduce the price--flexibility patterns obtained under the bilevel formulation.


\begin{figure}[h]
    \centering
    \includegraphics[width=1.0\textwidth]{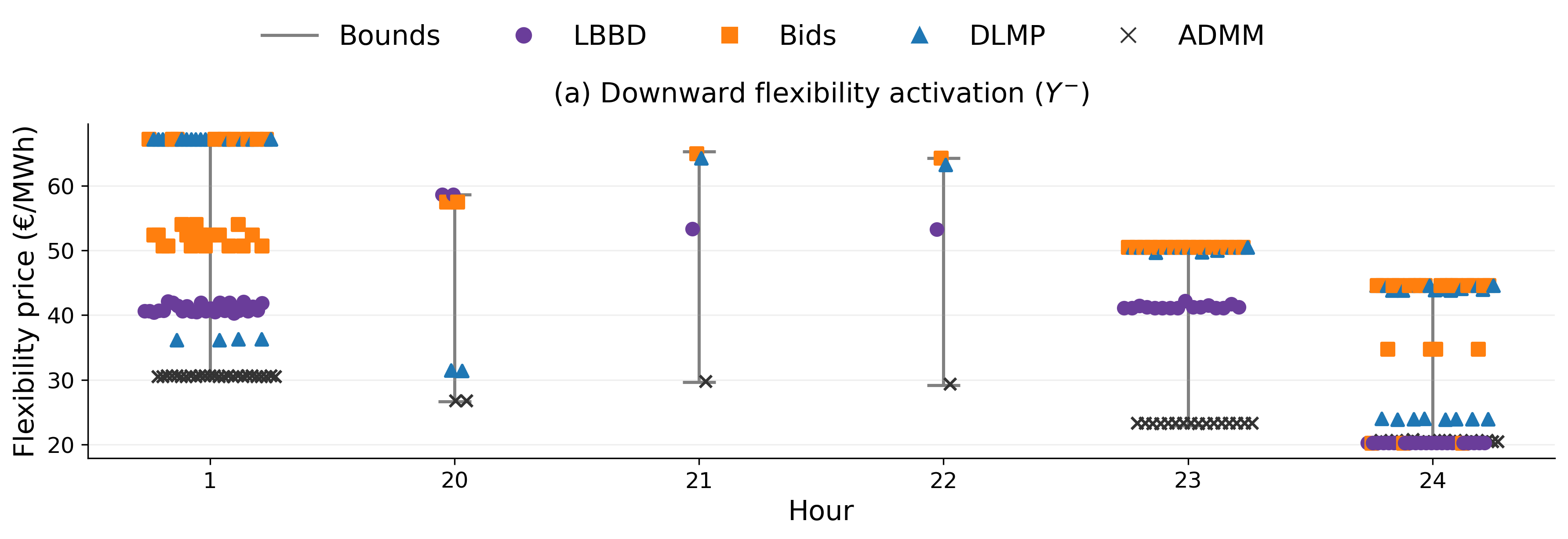}
    \caption{Comparison of downward flexibility remuneration prices under different coordination mechanisms.}
    \label{Comparacion_Lambda_4_Metodos_Yneg}
\end{figure}

Figure~\ref{Comparacion_Lambda_4_Metodos_Yneg} compares the downward flexibility remuneration prices across the different coordination mechanisms. Although it achieves objective values close to LBBD, ADMM systematically produces prices near the lower admissible bound. This behavior is consistent with its coordination principle, where the economic signal is derived from the dual variables associated with matching the flexibility exchanged between the MV network and the ECs. Although these dual variables translate into remuneration prices, they primarily reflect coordination conditions rather than explicitly accounting for how different remuneration levels affect the optimal EC response. Conversely, Bids and DLMP exhibit limited price differentiation, with remuneration levels concentrated near the upper admissible bound during hours 20–23. Although some differentiation emerges at hours 1 and 24, prices remain clustered around a few distinct values, suggesting these mechanisms capture ECs' price sensitivity only partially. This limitation becomes particularly evident when compared with LBBD, which adjusts remuneration across the admissible intervals rather than concentrating prices at a few levels.

Table~\ref{tab:flexibility_deviations} further examines these pricing patterns by summarizing deviations in downward flexibility provision relative to LBBD. LBBD-I and Bids exhibit nearly identical flexibility responses, with a mean deviation of only $-0.25\%$ and a median of zero. This similarity is particularly noteworthy given their different price-setting mechanisms. This suggests that, under the operating conditions considered, different remuneration levels can yield similar flexibility quantities, potentially reflecting activation thresholds beyond which additional remuneration produces limited changes in the EC response. This also indicates that appropriately constructed price–quantity bids can approximate the flexibility response obtained through bilevel coordination. However, their effectiveness depends on how accurately the submitted offers represent the price sensitivity of the ECs. In contrast, ADMM tends to mobilize more flexibility, with a mean deviation of $15.75\%$, whereas DLMP-based methods generally deliver less, with a mean deviation of $-17.89\%$. These differences further show that similar objective values can conceal substantially different flexibility responses.

\begin{table}[htbp]
\centering
\caption{Downward flexibility deviations relative to LBBD.}
\label{tab:flexibility_deviations}
\begin{tabular}{lrrrr}
\hline
\textbf{Method} & \textbf{Mean (\%)} & \textbf{Median (\%)}
& \textbf{Min (\%)} & \textbf{Max (\%)} \\
\hline
LBBD-I & -0.25 &  0.00 &  -5.97 &  0.23 \\
Bids   & -0.25 &  0.00 &  -5.97 &  0.23 \\
ADMM   & 15.75 & 18.14 &  -0.02 & 43.60 \\
DLMP-based  & -17.89 & -8.43 & -72.12 &  0.23 \\
\hline
\end{tabular}
\end{table}

Overall, the comparison shows that, although different coordination mechanisms can achieve similar objective values, their ability to capture the relationship between flexibility remuneration and the responses of participating actors may differ. While the bilevel formulation explicitly incorporates this relationship by anticipating the ECs' optimal responses to price signals, the results suggest that bid-based mechanisms can provide an alternative representation of price-sensitive flexibility, provided that the submitted price–quantity offers adequately reflect the ECs' underlying responses.

\subsection{Large system performance}
Following the results for Case I, we evaluate the LBBD-I and LBBD-II formulations on the larger Case II, which includes more network buses, consumers, and DERs. We exclude the original LBBD algorithm from the comparison, as its computational burden prevents completion of even the first iteration in more than one hour. To examine the effect of increasing the number of participating ECs, we consider five scenarios, denoted as Sc1–Sc5, to distinguish them from those analyzed in the previous sections. Four ECs are considered, connected to MV buses 7 (EC1), 32 (EC2), 14 (EC3), and 23 (EC4), with EC3 and EC4 represented by the CIGRE 18-bus LV-DNs previously used in Case I. The scenarios progressively incorporate additional ECs: Sc1 includes EC1; Sc2 includes EC1 and EC2; Sc3 adds EC3; Sc4 considers EC1, EC2, and EC4; and Sc5 includes all four ECs. In each scenario, the nonparticipating ECs are represented as conventional MV demand, while the congestion threshold remains fixed at 80\%. Thus, Table~\ref{tab_four_ec_scalability} summarizes the economic and computational performance of both formulations. The table reports the objective values, total downward flexibility, and average remuneration prices for LBBD-I, along with the corresponding percentage deviations for LBBD-II. The table also presents the computation times and number of iterations each formulation requires. Across all scenarios, flexibility is activated only for EC1 and EC2, whereas EC3 and EC4 receive no flexibility requests. Consequently, incorporating these additional ECs increases the size of the coordination problem without introducing additional flexibility providers into the activated set.

\begin{table*}[h]
\centering
\caption{Economic and computational performance of LBBD-I and LBBD-II across EC configurations.}
\label{tab_four_ec_scalability}
\setlength{\tabcolsep}{3pt}
\small
\renewcommand{\arraystretch}{1.15}
\resizebox{\textwidth}{!}{
\begin{tabular}{lrrrrrrrrrrrr}
\toprule
& \multicolumn{4}{c}{Objective function}
& \multicolumn{2}{c}{Flexibility}
& \multicolumn{2}{c}{Price}
& \multicolumn{2}{c}{Time (s)}
& \multicolumn{2}{c}{Iterations} \\
\cmidrule(lr){2-5}\cmidrule(lr){6-7}\cmidrule(lr){8-9}\cmidrule(lr){10-11}\cmidrule(l){12-13}
Scenario & $F^{\mathrm{HPR}}$ & $\Delta$ (\%) & $\sum_e\Phi_e$ & $\Delta$ (\%)
& $\sum_{e,t}F^-_{e,t}$ & $\Delta$ (\%)
& $\overline{\lambda^{fx}}$ & $\Delta$ (\%)
& I & II & I & II \\
\midrule
Sc1 & 829.98 & -0.10 & 180.11 & -0.13 & 22.50 & +108.62 & 36.04 & 39.31 & 38.4 & 43.2 & 5 & 5 \\
Sc2 & 801.31 & -0.08 & 391.62 & -0.19 & 92.63 & -3.39 & 31.47 & 36.80 & 356.4 & 84.2 & 6 & 6 \\
Sc3 & 773.55 & -0.06 & 438.59 & -0.14 & 92.63 & -17.92 & 31.47 & 38.31 & 558.5 & 94.2 & 6 & 6 \\
Sc4 & 799.12 & -0.06 & 466.42 & -0.13 & 92.63 & -17.92 & 31.48 & 54.68 & 533.4 & 90.2 & 7 & 6 \\
Sc5 & 771.97 & -0.12 & 513.40 & -0.12 & 92.63 & -3.54 & 31.48 & 44.91 & 615.5 & 96.2 & 7 & 6 \\
\bottomrule
\end{tabular}}
\end{table*}

Regarding economic performance, the results follow the same patterns observed in Case I. In this regard, the objective-function deviations remain below 0.2\% for both the HPR and the ECs across all scenarios, with LBBD-II consistently yielding slightly lower objective values due to its relaxed formulation. However, larger differences arise in the flexibility quantities and remuneration prices, indicating that the McCormick relaxation can alter the price–flexibility relationship even when the resulting objective values remain close. In terms of computational performance, LBBD-II becomes substantially faster as additional ECs are incorporated, reducing the computation time from 615.5~s to 96.2~s in Sc5. By contrast, the number of iterations remains similar across formulations, indicating that the computational improvement primarily comes from reduced complexity at each iteration rather than fewer LBBD iterations.

\begin{figure}[h]
    \centering
    \includegraphics[width=0.6\textwidth]{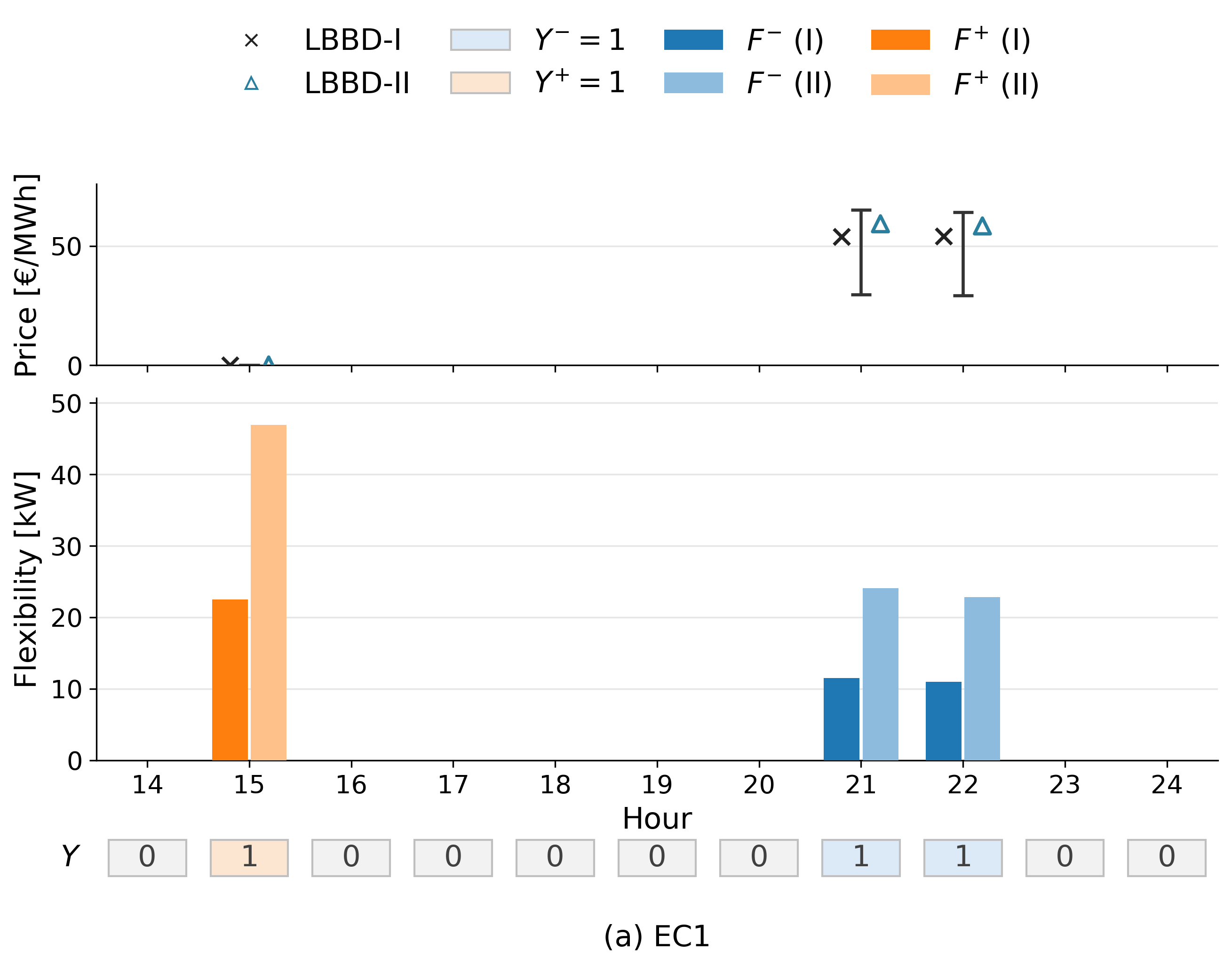}
    \caption{Comparison of flexibility remuneration prices and responses between LBBD-I and LBBD-II in Sc1.}
    \label{fig_EC1_price_flexibility_1}
\end{figure}

\begin{figure}[h]
    \centering
    \includegraphics[width=1.0\textwidth]{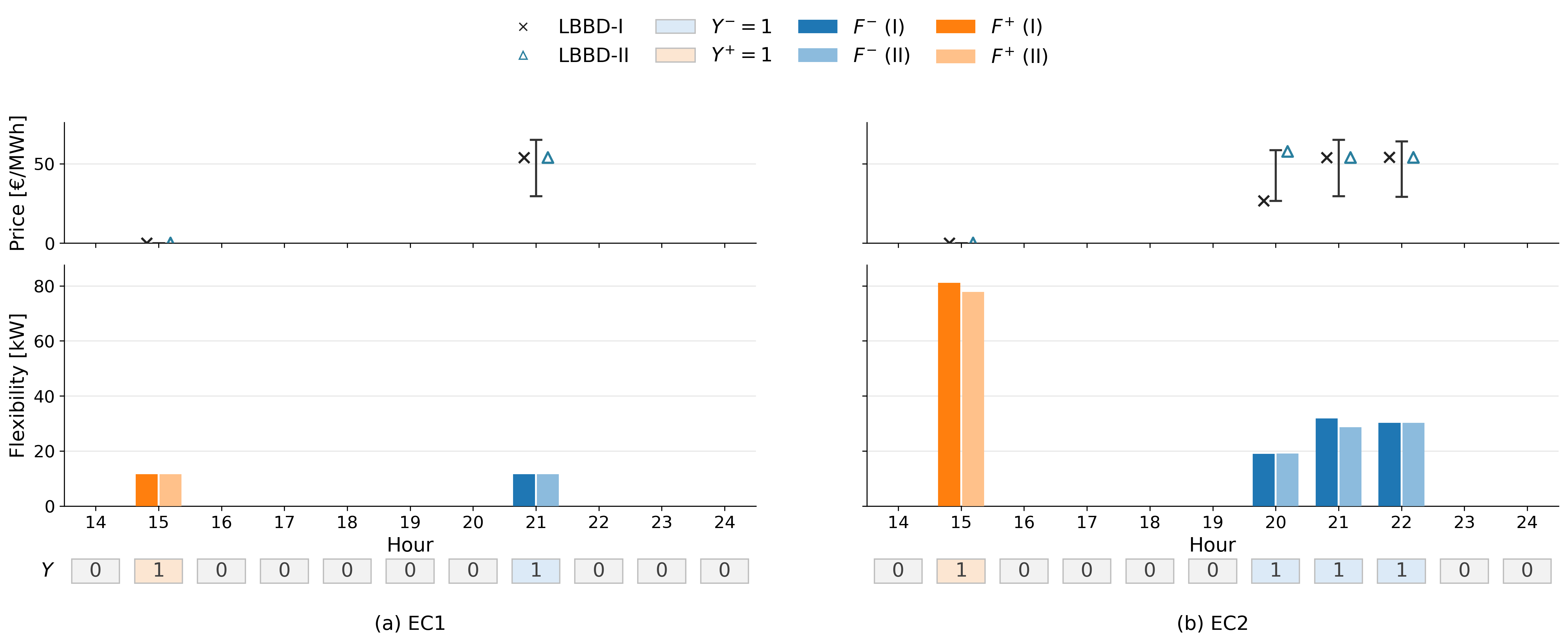}
    \caption{Comparison of flexibility remuneration prices and responses between LBBD-I and LBBD-II in Sc5.}
    \label{fig_EC1_price_flexibility_2}
\end{figure}

Figures~\ref{fig_EC1_price_flexibility_1} and~\ref{fig_EC1_price_flexibility_2} illustrate the price–flexibility relationship obtained with LBBD-I and LBBD-II for Sc1 and Sc5, respectively. In Sc1, relatively small differences in remuneration prices between the two formulations lead to substantially different flexibility responses, particularly during hours 21 and 22, where LBBD-II delivers about twice the flexibility of LBBD-I. In contrast, Sc5 exhibits a more similar flexibility response between the two formulations, despite differences in the remuneration prices. These results suggest that the flexibility response is not proportional to price variations and may depend on whether the remuneration is sufficient to induce changes in the ECs' optimal operating decisions. Consequently, the impact of the McCormick relaxation on flexibility provision depends on the resulting price differences and on the operational response of the participating ECs.

Another pattern consistent with Case I is observed in the remuneration prices during the evening hours. In both scenarios, the prices obtained during periods of downward flexibility exceed their admissible lower bounds, indicating that additional remuneration is required to incentivize the corresponding flexibility response. This behavior reinforces the role of endogenous pricing in coordinating the MV operator's flexibility requirements with the ECs' operational decisions, while also illustrating why relatively small differences in objective values between LBBD-I and LBBD-II do not necessarily imply equivalent price–flexibility outcomes.

\subsection{Price–Flexibility Thresholds}
The results in Section \ref{Comparison_methods} suggested that the bid-based mechanism could provide an alternative to bilevel coordination, although its economic performance depends on how accurately the submitted offers represent the ECs' price––flexibility responses. To further investigate this relationship, we conducted a sensitivity analysis using selected scenarios from Case I. For each scenario, we solved the first two stages of the coordination framework to identify the hours and directions of flexibility activation. We then solved each participating EC optimization problem 200 times using independently generated random remuneration prices for the activated hours, while retaining all operational constraints. Since this experiment does not involve solving the bilevel problem, the admissible remuneration interval was extended from 50\%–110\% to 10\%–500\% of the surplus energy compensation price. This wider interval allows us to examine whether the flexibility responses concentrate around distinct levels associated with changes in remuneration.

\begin{figure}[h!]
    \centering
    \includegraphics[width=0.95\textwidth]{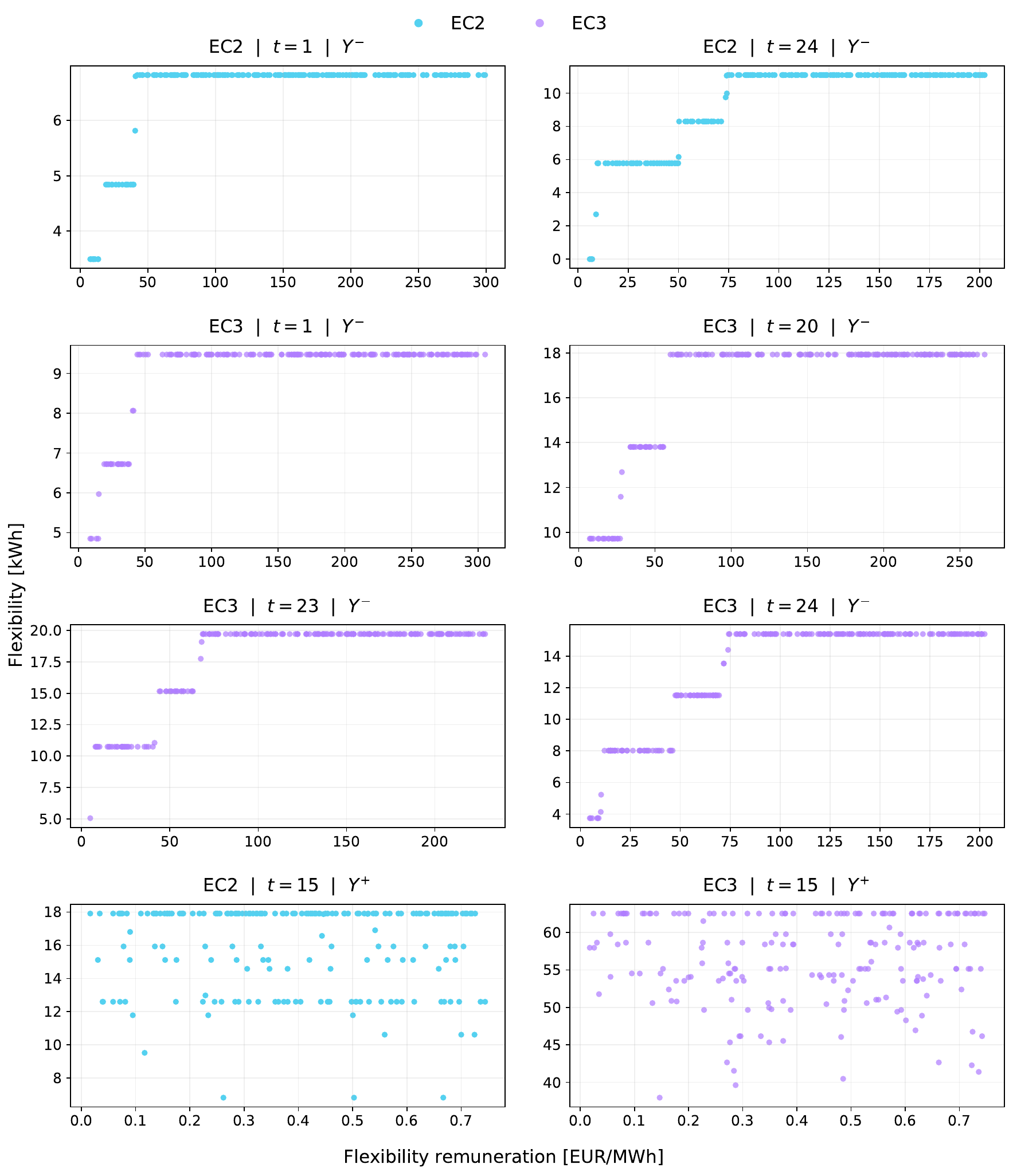}
    \caption{Price–flexibility response of ECs under random remuneration signals.}
    \label{Fig_S23_Price_Flexibility}
\end{figure}

Figure~\ref{Fig_S23_Price_Flexibility} presents the results for scenario S23, which exhibits the highest number of flexibility activations among the 30 scenarios, with eight activations distributed between EC2 and EC3. Each point represents the optimal flexibility provided by an EC under a randomly generated remuneration profile, with the horizontal and vertical axes indicating the remuneration price and the corresponding flexibility quantity, respectively. For downward flexibility ($Y^-$), the responses exhibit a clear stepwise pattern, with flexibility remaining nearly constant over relatively wide price intervals before increasing to another level. This behavior suggests remuneration thresholds beyond which EC members are willing to shift additional demand, reflecting the opportunity costs of modifying their baseline consumption. In contrast, upward flexibility ($Y^+$) does not exhibit the same pattern, as its provision is constrained by the requirement to compensate for downward demand adjustments over the scheduling horizon. Moreover, the remuneration prices for upward flexibility remain comparatively low because the corresponding surplus energy compensation price, used as the reference for the admissible interval, is close to zero during the activated hour.

These results suggest that identifying price thresholds could support the construction of more representative price–flexibility offers without explicitly solving the bilevel coordination problem. ECs could independently evaluate their responses to different remuneration signals and use the resulting flexibility levels to construct feasible offers for the MV operator. However, the observed stepwise behavior depends on the assumed flexibility cost structure, which links each member's opportunity cost to its available PV and BESS capacity relative to demand. More heterogeneous cost structures could produce different responses and less clearly defined thresholds. Therefore, further investigation is needed to determine whether this behavior persists under alternative representations of users' flexibility costs. If these thresholds can be consistently identified, a potential algorithm for generating bidding curves could involve solving each EC problem under randomly generated remuneration profiles, identifying the resulting price thresholds, and constructing candidate offers from their possible combinations across activated hours. Each candidate would then be evaluated against the EC's operational constraints, retaining only feasible price–flexibility offers for submission to the MV operator.

\section{Conclusions}\label{Chap_Conclusions}
\label{sec:conclusions}
This paper proposed a bilevel optimization framework to coordinate flexibility provided by LV ECs in response to MV-DN congestion requirements through endogenous remuneration prices. In the bilevel formulation, the MV operator determines remuneration prices while optimizing network operation, including conventional generation, DER dispatch, congestion management, and PV curtailment. In response, each EC minimizes its operating costs by scheduling demand flexibility, PV, BESS, and grid exchanges subject to LV network constraints. The resulting problem retains discrete lower-level decisions related to BESS operation and demand flexibility, limiting conventional duality-based reformulations. To address this challenge, we developed an LBBD algorithm that enforces lower-level optimality through affine cuts derived from the ECs' optimal responses. We also proposed two scalable formulations, LBBD-I and LBBD-II, to reduce computational complexity through linearized EC network models and McCormick relaxations of the bilinear price–flexibility terms, respectively.

Numerical results from MV-DNs and LV-DNs of different sizes and configurations showed that the proposed LBBD algorithm can solve bilevel coordination problems with discrete lower-level decisions while preserving the original EC formulations. The scalable alternatives substantially reduced computation times, enabling the analysis of larger systems, although the McCormick relaxation introduced differences in the resulting flexibility quantities and remuneration prices despite relatively small objective-function deviations. The results also showed that the ECs' flexibility response is sensitive to remuneration prices, with relatively small price variations potentially leading to substantial changes in flexibility provision. This highlights the importance of explicitly accounting for the price–flexibility relationship when coordinating the objectives of the MV operator and the ECs. Compared with alternative coordination mechanisms, the bid-based approach produced flexibility responses closest to the bilevel formulation, suggesting that well-constructed price–quantity offers can be a practical alternative, provided they adequately capture the ECs' underlying price sensitivity.

Future research could explore the use of the HPR structure to construct price–quantity offer curves that approximate the ECs' optimal flexibility responses, allowing coordination without explicitly solving the bilevel problem. Such an approach could exploit the information exchanged during the LBBD process to develop bid-based representations or alternative cuts that capture the price–flexibility relationship more efficiently. Another direction is to improve the scalable formulations by exploring tighter alternatives to the McCormick relaxation or different optimality cuts, aiming to reduce computational complexity while limiting distortions in flexibility provision and remuneration prices. Finally, incorporating uncertainty in demand, renewable generation, and market prices through stochastic or robust optimization would extend the framework to more realistic operating conditions. This extension could also be integrated into a model predictive control scheme to periodically update flexibility requirements and remuneration decisions as new information becomes available.

\section*{Funding}
This work has been supported by ANID FONDECYT Iniciación 11240745. The funders had no role in the study design, data collection and analysis, decision to publish, or preparation of the manuscript.

\bibliographystyle{elsarticle-num-names}
\bibliography{references}
\end{document}